\documentclass{amsart}
\usepackage[a4paper,margin=1.4in]{geometry}
\usepackage{amsfonts}
\usepackage{amsmath}
\usepackage{amsthm}
\usepackage{hyperref}
\newtheorem{theorem}{Theorem}[section]
\newtheorem{proposition}[theorem]{Proposition}
\newtheorem{corollary}[theorem]{Corollary}
\newtheorem{lemma}[theorem]{Lemma}
\author{Ben Andrews}
\address{Mathematical Sciences Institute, Australian National University, ACT 2601, Australia}
\email{Ben.Andrews@anu.edu.au}
\author{Min Chen}
\address{Mathematical Sciences Institute, Australian National University, ACT 2601, Australia}
\email{Min.Chen1@anu.edu.au}
\author{Xintao Luo}
\address{Mathematical Sciences Institute, Australian National University, ACT 2601, Australia}
\email{Xintao.Luo@anu.edu.au}
\keywords{Signed power curvature flow, embedded plane curves, convexification, chord-arc estimates, point extinction, limiting shapes}
\subjclass[2020]{Primary 53E10; Secondary 53A04, 35K65, 35K67}
\title{A Grayson Theorem for Signed Power Curvature Flow}
\date{}
\begin{document}
\begin{abstract}
We prove that, for every $\alpha>0$, a smooth embedded closed plane curve evolving by the signed $\alpha$-power curvature flow becomes strictly convex before shrinking to a point in finite time. The rescaled curve converges smoothly to an ellipse when $\alpha=1/3$ and to a circle when $\alpha>1/3$. Thus the initial convexity assumption can be removed from the classical point extinction result and the limiting shape classification.  
\end{abstract}
\maketitle
\section{Introduction}
In this paper, we study the signed power curvature flow
\begin{align}\label{power}
\frac{\partial X}{\partial t}=-\left(\operatorname{sgn}\kappa\right)\left|\kappa\right|^\alpha N,
\end{align}
where $\alpha>0$, $\kappa$ is the signed curvature, and $N$ is the outward unit normal.

For smooth strictly convex closed curves, finite time contraction to a point was established in \cite{Andrews-1998} for every $\alpha>0$.  Gage and Hamilton \cite{Gage-Hamilton} proved round point convergence for $\alpha=1$. The first author \cite{Andrews-1996,Andrews-1998,Andrews-2003} completely classified the limiting shapes for $\alpha\geq 1/3$. The area-normalized curves converge smoothly to an ellipse for $\alpha=1/3$ and to a circle for $\alpha>1/3$. In the subaffine range $0<\alpha<1/3$, the asymptotic behavior is different, and the normalized curves do not necessarily converge to a circle \cite{Andrews-2002}.

In his seminal work, Grayson \cite{Grayson} proved that every smooth embedded closed plane curve becomes convex under the flow with $\alpha=1$. This raises the important question of whether the initial convexity assumption can be removed from the point-extinction theorem for $\alpha>0$ and the classification of limiting shapes for $\alpha\geq 1/3$.

At the affine exponent $\alpha=1/3$, Angenent, Sapiro, and Tannenbaum \cite{Angenent-Sapiro-Tannenbaum} made progress in this direction by proving point extinction and asymptotic convexity. More precisely, they showed that
\[
\lim_{t\to T}\int_{\Sigma_t}\kappa_-\mathrm ds=0,
\]
where $\kappa_-=\max\{-\kappa,0\}$ and $T$ is the maximal existence time. Chou and Zhu \cite[Chapter~8]{Chou-Zhu} subsequently extended this asymptotic convexity result to all $0<\alpha<1$ and showed that the terminal set is either a point or a line segment. However, this estimate alone neither implies eventual convexity nor determines the normalized limiting shape.

Our main result is the following.
\begin{theorem}\label{thm:main}
For every $\alpha>0$, the signed $\alpha$-power curvature flow \eqref{power} starting from any smooth embedded closed plane curve admits a unique solution that becomes strictly convex before shrinking to a point in finite time.  The rescaled curves converge smoothly to an ellipse for $\alpha=1/3$ and to a circle for $\alpha>1/3$.
\end{theorem}
Section~\ref{section1} treats the superlinear power curvature flows within a larger class of convex speeds. Since the flow is degenerate at points with vanishing curvature, we approximate the given flow by regularized flows. Applying the two-point maximum principle, we obtain uniform estimates for the chord-arc profile and control the curvature pinching. The bound for the spatial derivative of the speed gives the compactness needed to pass from approximations to a solution of the original flow. Our approach works for a broader class of continuous odd, nondecreasing speeds that are positive and convex for positive curvature.

Huisken \cite{Huisken} introduced the chord-arc comparison for curve shortening flow with $\alpha=1$ and combined it with a blow-up argument and the classification of singularities to deduce Grayson's theorem. The first author and Bryan \cite{Andrews-Bryan} refined this estimate using an arctangent profile that gives a curvature bound and hence a direct proof of Grayson's theorem. Here we use an inverse hyperbolic sine profile to extend the chord-arc comparison to convex speeds. For other geometric applications of the two-point function method, see the survey \cite{Andrews-2014}, which also suggests extending the method to powers of curvature.

Section~\ref{section2} concerns the sublinear power curvature flows. The nesting of the tangent image of concave arcs allows the upper and lower arcs over the interior of the horizontal projection to be represented as graphs in one fixed coordinate system at sufficiently late times. Their separation controls the outward graph speeds and hence the negative curvature. A cosine barrier then bounds the time needed to eliminate all concavity. Comparing the lifetime and the concavity-removal time yields eventual convexity.
\section{Flows by Convex Functions of Curvature}\label{section1}
We consider the solution of the curvature flow
\begin{align}\label{flow}
\frac{\partial X}{\partial t}=-F\left(\kappa\right)N,
\end{align}
with a smooth embedded closed plane curve as initial data. We establish the existence of the solution and $C^2$ round-point convergence when $F\in C\left(\mathbb R\right)$ is odd and nondecreasing and is positive and convex on $\left(0,+\infty\right)$. We also prove smooth round-point convergence under additional derivative bounds at large positive curvature.
\subsection{The Chord-Arc Profile}
For a family of embedded closed curves $\left\{\Sigma_t\right\}$, we write $L\left(t\right)$ for the total length of $\Sigma_t$, $\ell\left(x,y,t\right)$ for the shorter arclength between $X\left(x,t\right)$ and $X\left(y,t\right)$, and $d\left(x,y,t\right)$ for the chord length between them. We also denote by $\tilde\ell\left(x,y,t\right)$ the length of the positively oriented arc from $X\left(x,t\right)$ to $X\left(y,t\right)$ for $x\neq y$. We now estimate the chord-arc profile for flows with convex speed functions.
\begin{theorem}\label{thm:chord-arc}
Assume that $F\in C^\infty\left(\mathbb R\right)$ is an odd and nondecreasing function which is positive and convex on $\left(0,+\infty\right)$ and that $X\colon\Sigma\times\left[0,T\right)\to\mathbb R^2$ is a smooth family of embedded closed curves evolving by the curvature flow \eqref{flow}. Then there exists a constant $\sigma_0$ depending only on the initial curve such that
\[
d\left(x,y,t\right)\ge L\left(t\right)\varphi\left(\frac{\ell\left(x,y,t\right)}{L\left(t\right)},\sigma\left(t\right)\right),
\]
where
\[
\varphi\left(z,\tau\right)=\mathrm e^\tau\operatorname{arcsinh}\frac{\sin{\pi z}}{\pi\mathrm e^\tau},\ \sigma\left(t\right)=\sigma_0+\log\frac{L\left(0\right)}{L\left(t\right)}.
\]
Consequently, 
\[
\kappa\left(x,t\right)^2\le\frac{4\pi^2}{L\left(t\right)^2}+4\mathrm e^{-2\sigma_0}L\left(0\right)^{-2}.
\]
\end{theorem}
We begin our proof by listing the properties of $\varphi$. Here and below, primes on $\varphi$ denote derivatives with respect to $z$.
\begin{lemma}
For each $\tau\in\mathbb R$, the function $\varphi\left(z,\tau\right)$ is strictly concave on $\left[0,1\right]$ and symmetric about $z=1/2$. For $0<z\le1/2$, it satisfies
\[
0\le\varphi^\prime<1,\ \varphi^{\prime\prime}<0,\ 0<\frac{\partial\varphi}{{\partial\tau}}<\varphi-z\varphi^\prime,
\]
with the Taylor expansion
\[
\varphi\left(z,\tau\right)=z-\frac{\pi^2+\mathrm e^{-2\tau}}6z^3+O\left(z^5\right),\ z\to0.
\]
\end{lemma}
\begin{proof}
Direct differentiation gives
\[
\varphi^\prime=\frac{\cos\pi z}{\sqrt{1+\pi^{-2}\mathrm e^{-2\tau}\sin^2\pi z}},\ \varphi^{\prime\prime}=-\frac{\pi\left(1+\pi^{-2}\mathrm e^{-2\tau}\right)\sin\pi z}{\left(1+\pi^{-2}\mathrm e^{-2\tau}\sin^2\pi z\right)^{3/2}},
\]
and
\[
\frac{\partial\varphi}{\partial\tau}=\mathrm e^\tau\left(\frac\varphi{\mathrm e^\tau}-\tanh\frac\varphi{\mathrm e^\tau}\right),\ \varphi-z\varphi^\prime-\frac{\partial\varphi}{\partial\tau}=\frac{\sin\pi z-\pi z\cos\pi z}{\pi\sqrt{1+\pi^{-2}\mathrm e^{-2\tau}\sin^2\pi z}}.
\]
The symmetry and the Taylor expansion follow from the definition.
\end{proof}
For the comparison argument, the parameter $\tau$ is chosen as a piecewise linear function of $\log L\left(t\right)$:
\[
\tau\left(t\right)=\max\left\{\tau_0+\eta_0\log\frac{L\left(0\right)}{L\left(t\right)},\frac{\tau_0}{\eta_0}+\log\frac{L\left(0\right)}{L\left(t\right)}\right\}
\]
for some $\tau_0\le0$ and $0<\eta_0<1$ to be determined later. Thus $\tau^\prime=-\eta L^{-1}L^\prime$ with $\eta=\eta_0$ until $\tau=0$ and $\eta=1$ thereafter. At the transition we use the left derivative. Define two auxiliary functions by
\[
Z\left(x,y,t\right)=d\left(x,y,t\right)-L\left(t\right)\varphi\left(\frac{\ell\left(x,y,t\right)}{L\left(t\right)},\tau\left(t\right)\right),
\]
on $\Sigma\times\Sigma\times\left[0,T\right)$ and
\[
Y\left(x,y,t\right)=\frac{Z\left(x,y,t\right)}{d\left(x,y,t\right)^3},\ x\neq y.
\]
The behavior of $Y$ near the diagonal controls the curvature.
\begin{proposition}
The function $Z$ is continuous everywhere and is spatially smooth off the diagonal. The function $Y$ is continuous on $\Sigma\times\Sigma\times\left[0,T\right)$ if we define
\[
Y\left(x,x,t\right)=\frac1{24}\left(\frac{4\pi^2+4\mathrm e^{-2\tau\left(t\right)}}{L\left(t\right)^2}-\kappa\left(x,t\right)^2\right).
\]
If $\Sigma_t$ is a circle, then $Y>0$ at time $t$.
\end{proposition}
\begin{proof}
The continuity of $Z$ is clear. Since $\varphi$ is symmetric about $z=1/2$, replacing $\ell$ by the smooth length $\tilde\ell$ in the definition of $Z$ leaves $Z$ unchanged. Then $Z$ is spatially smooth off the diagonal. The continuity of $Y$ follows from the Taylor expansion of $\varphi$ and the following chord-arc expansion (see \cite[Proof of Lemma~2]{Andrews-Bryan} or \cite[(3.15)]{Andrews-Chow-Guenther-Langford}):
\[
d\left(x,y,t\right)=\ell\left(x,y,t\right)-\frac{\ell\left(x,y,t\right)^3}{24}\left(\kappa\left(p,t\right)^2+O\left(\ell\left(x,p,t\right)+\ell\left(y,p,t\right)\right)\right),
\]
as $x,y\to p$.

If $\Sigma_t$ is a circle, then $Y>0$ at time $t$ since $\operatorname{arcsinh}u<u$ for $u>0$ and
\[
d=\frac L\pi\sin\frac{\pi\ell}L,\ \kappa\equiv\frac{2\pi}L.
\]
\end{proof}
It suffices to show that $Y>0$. The process of applying the maximum principle begins with the determination of the initial value for $\tau$.
\begin{proposition}
There exists $\tau_0\le0$ such that $Y>0$ on $\Sigma\times\Sigma\times\left\{0\right\}$.
\end{proposition}
\begin{proof}
Choose $\tau_*\le0$ such that
\[
\frac{4\pi^2+4\mathrm e^{-2\tau_*}}{L\left(0\right)^2}-\max_{\Sigma_0}\left|\kappa\right|^2>0.
\]
Then $Y>0$ on an open neighborhood $U$ of the diagonal of $\Sigma_0\times\Sigma_0$ if $\tau\left(0\right)=\tau_*$. Since $u^{-1}\operatorname{arcsinh}u$ converges to $0$ as $u\to+\infty$, there exists $\tau_0\le\tau_*$ such that
\[
\min_{\left(x,y\right)\notin U}d\left(x,y,0\right)>L\left(0\right)\mathrm e^{\tau_0}\operatorname{arcsinh}\frac{\mathrm e^{-\tau_0}}{\pi}.
\]
By $\partial_\tau\varphi\ge0$, $\tau_0$ satisfies the requirement.
\end{proof}
By continuity, $Y>0$ in $\Sigma\times\Sigma\times\left[0,t_0\right]$ for some $t_0>0$. Suppose, to the contrary, that the strict inequality $Y>0$ is violated for the first time at $\left(x,y,t\right)$. We distinguish two cases according to whether $x=y$ or $x\neq y$. To exclude these two cases, we use the convexity of $F$ on $\left[0,+\infty\right)$.
\begin{lemma}
Assume that $F\in C^\infty\left(\mathbb R\right)$ is odd and nondecreasing and is positive and convex on $\left(0,+\infty\right)$. Then the functions $\kappa^{-1}F\left(\kappa\right)$ and $F^\prime\left(\kappa\right)$ are nondecreasing on $\left(0,+\infty\right)$ and satisfy $\kappa^{-1}F\left(\kappa\right)\le F^\prime\left(\kappa\right)$. For any $\gamma_1,\gamma_2\ge0$ with $\gamma_1+\gamma_2\ge1$, $\kappa^{\gamma_1}F\left(\kappa^{\gamma_2}\right)$ is convex on $\left(0,+\infty\right)$, with strict convexity whenever $\gamma_1+\gamma_2>1$.
\end{lemma}
\begin{proof}
The first assertion follows from convexity and $F\left(0\right)=0$. Differentiation gives
\[
\left(\kappa^{\gamma_1}F\left(\kappa^{\gamma_2}\right)\right)^\prime=\left(\gamma_1\frac{F\left(\kappa^{\gamma_2}\right)}{\kappa^{\gamma_2}}+\gamma_2F^\prime\left(\kappa^{\gamma_2}\right)\right)\kappa^{\gamma_1+\gamma_2-1}.
\]
The factor in parentheses is positive and nondecreasing. The remaining factor is nondecreasing for $\gamma_1+\gamma_2\ge1$ and strictly increasing for $\gamma_1+\gamma_2>1$, which proves the convexity assertions.
\end{proof}
Now we can rule out the first case.
\begin{proposition}
The function $Y$ cannot attain zero for the first time on the diagonal.
\end{proposition}
\begin{proof}
Set $c\left(t\right)=4L\left(t\right)^{-2}\mathrm e^{-2\tau\left(t\right)}>0$. Then $c^\prime\ge0$. If $Y$ attains zero for the first time at $\left(x,x,t\right)$, then
\[
\kappa\left(x,t\right)^2=\frac{4\pi^2}{L\left(t\right)^2}+c\left(t\right)=\max_{\Sigma_t}\left|\kappa\right|^2>0,
\]
which implies $\partial_s\kappa\left(x,t\right)=0$ and that $\Sigma_t$ is not a circle.

Let $s$ be signed arclength based at $x$ at the time $t$. Using the evolution equation $\partial_t\kappa=\partial_{ss}F\left(\kappa\right)+\kappa^2F\left(\kappa\right)$ with the following Taylor expansions
\[
d\left(x-s,x+s\right)=2\left|s\right|-\frac{\kappa^2}3\left|s\right|^3+\frac{-12\kappa\kappa_{ss}-4\kappa_s^2+3\kappa^4}{180}\left|s\right|^5+O\left(\left|s\right|^7\right)
\]
as $s\to0$ and
\[
\varphi\left(z,\tau\right)=z-\frac{\mathrm e^{-2\tau}+\pi^2}6z^3+\frac{9\mathrm e^{-4\tau}+10\pi^2\mathrm e^{-2\tau}+\pi^4}{120}z^5+O\left(z^7\right)
\]
as $z\to0$, we obtain
\begin{align*}
0\ge&24\left.\left(\frac\partial{\partial t}-5F^\prime\left(\kappa\left(x,t\right)\right)\frac{\partial^2}{\partial s^2}\right)\right|_{s=0}Y\left(x-s,x+s,t\right)\\
=&2\left(\frac{2\pi}L\right)^2\left(-\frac1L\frac{\partial L}{\partial t}\right)-2\left|\kappa\right|^3F\left(\left|\kappa\right|\right)+c^\prime+4c\kappa^2F^\prime\left(\kappa\right).
\end{align*}
Since $\kappa F\left(\kappa\right)$ is even and strictly convex, strict Jensen's inequality gives
\[
2\left(\frac{2\pi}L\right)^2\left(-\frac1L\frac{\partial L}{\partial t}\right)=2\left(\frac{2\pi}L\right)^2\frac1L\int_{\Sigma_t}\kappa F\mathrm ds>2\left(\frac{2\pi}L\right)^3F\left(\frac{2\pi}L\right).
\]
For $0\le a\le b$, the inequalities $u^{-1}F\left(u\right)\le F^\prime\left(u\right)\le F^\prime\left(b\right)$ for $0<u\le b$ give
\begin{align*}
b^3F\left(b\right)-a^3F\left(a\right)=&\int_a^b\left(3u^2F\left(u\right)+u^3F^\prime\left(u\right)\right)\mathrm du\\
\le&4F^\prime\left(b\right)\int_a^bu^3\mathrm du=\left(b^4-a^4\right)F^\prime\left(b\right).
\end{align*}
Choosing $a=2\pi L^{-1}$ and $b=\left|\kappa\right|$, we obtain a contradiction:
\[
0\ge24\left.\left(\frac\partial{\partial t}-5F^\prime\left(\kappa\left(x,t\right)\right)\frac{\partial^2}{\partial s^2}\right)\right|_{s=0}Y\left(x-s,x+s,t\right)>c^\prime+2c^2F^\prime\left(\kappa\right)>0.
\]
\end{proof}
From now on, we assume that $x\neq y$. Interchanging $x$ and $y$ if necessary, we may assume without loss of generality that the arc from $X\left(x,t\right)$ to $X\left(y,t\right)$ is of length $\ell\left(x,y,t\right)$. If $\ell=L\left(t\right)/2$, we use the smooth length $\tilde \ell\left(x,y,t\right)$ of the oriented arc. Note that $\left(x,y,t\right)$ is a zero and a spatial minimizer of $Z$, and $\Sigma_t$ is not a circle. The first spatial derivatives of $Z$ at $\left(x,y,t\right)$ in arclength parameterization give
\[
\left\langle\mathrm T\left(x\right),w\right\rangle=\varphi^\prime=\left\langle\mathrm T\left(y\right),w\right\rangle,
\]
where $w$ is the unit vector pointing from $X\left(x,t\right)$ to $X\left(y,t\right)$. Let $Jw$ be the unit vector obtained by rotating $w$ counterclockwise by $\pi/2$. Decomposing $\mathrm T\left(x\right)$ and $\mathrm T\left(y\right)$ along $w$ and $Jw$ as
\[
\mathrm T\left(x\right)=\left(\cos\alpha\right)w+\left(\sin\alpha\right)Jw,\ \mathrm T\left(y\right)=\left(\cos\beta\right)w+\left(\sin\beta\right)Jw,
\]
for some $\alpha,\beta\in\mathbb R$, we obtain $\cos\alpha=\cos\beta=\varphi^\prime\in\left[0,1\right)$. The tangent directions at $x$ and $y$ either coincide or are reflections of each other across the line spanned by $w$. The strict concavity of $\varphi$ excludes the former as follows.
\begin{proposition}
The chord joining $X\left(x,t\right)$ and $X\left(y,t\right)$ intersects the curve only at its two endpoints, and the angles $\alpha,\beta$ can be chosen in $\left[-\pi/2,\pi/2\right]$ so that
\[
\alpha+\beta=0,\ \arccos\varphi^\prime=\left|\beta\right|\le\frac12\left|\int_x^y\kappa\mathrm ds\right|.
\]
\end{proposition}
\begin{proof}
See \cite[Proof of Theorem~1]{Andrews-Bryan} or \cite[Proof of Lemma~3.13]{Andrews-Chow-Guenther-Langford}.
\end{proof}
The time derivative of $Z$ is as follows:
\begin{align*}
0\ge\frac{\partial Z}{\partial t}=&\frac{\partial d}{\partial t}-\varphi^\prime\frac{\partial\ell}{\partial t}-L\frac{\partial\varphi}{\partial\tau}\tau^\prime-\frac{\partial L}{\partial t}\varphi+\frac\ell L\frac{\partial L}{\partial t}\varphi^\prime\\
=&-\left(F_x+F_y\right)\sin\beta+\varphi^\prime\int_x^y\kappa F\mathrm ds+\left(\varphi-\frac\ell L\varphi^\prime-\eta\frac{\partial\varphi}{\partial\tau}\right)\int_{\Sigma_t}\kappa F\mathrm ds,
\end{align*}
where we denote $F_x=F\left(\kappa\left(x,t\right)\right)$ and $F_y=F\left(\kappa\left(y,t\right)\right)$. Since $\kappa F\left(\kappa\right)$ is even and convex, Jensen's inequality gives
\[
\int_x^y\kappa F\mathrm ds\ge\ell\left(\frac1\ell\int_x^y\kappa\mathrm ds\right)F\left(\frac1\ell\int_x^y\kappa\mathrm ds\right)\ge\left|2\beta\right|F\left(\frac{\left|2\beta\right|}\ell\right).
\]
Similarly, since $\Sigma_t$ is not a circle,
\[
\int_{\Sigma_t}\kappa F\mathrm ds>2\pi F\left(\frac{2\pi}L\right).
\]
Combining these estimates with $\eta\partial_\tau\varphi\le\partial_\tau\varphi<\varphi-z\varphi^\prime$, we get
\[
\frac{\partial Z}{\partial t}>-\left(F_x+F_y\right)\sin\beta+\varphi^\prime\left|2\beta\right|F\left(\frac{\left|2\beta\right|}\ell\right)+2\pi F\left(\frac{2\pi}L\right)\left(\varphi-\frac\ell L\varphi^\prime-\eta\frac{\partial\varphi}{\partial\tau}\right).
\]

The second derivatives of $Z$ give
\[
\frac{D^2Z}{\left|\sin\beta\right|}=-\frac{\varphi^{\prime\prime}}{L\left|\sin\beta\right|}\left(\begin{array}{rr}1&-1\\-1&1\end{array}\right)+\frac{\left|\sin\beta\right|}{L\varphi}\left(\begin{array}{cc}1&1\\1&1\end{array}\right)
-\frac{\sin\beta}{\left|\sin\beta\right|}\left(\begin{array}{cc}\kappa_x&0\\0&\kappa_y\end{array}\right),
\]
where we use $d=L\varphi$ and denote $\kappa_x=\kappa\left(x,t\right),\kappa_y=\kappa\left(y,t\right)$. Since $F$ is odd, the above expression and the lower bound for $\partial_tZ$ remain unchanged if $\sin\beta,\kappa_x,\kappa_y$ are replaced by their respective negatives. Hence, we may assume without loss of generality that $\sin\beta>0$. To obtain the lower bound for $\partial_tZ$, it suffices to estimate the supremum of $F_x+F_y$ on the set of all pairs $\left(\kappa_x,\kappa_y\right)$ satisfying $D^2Z\ge0$. For notational convenience and precision, we define
\[
\Omega_{a,b}=\left\{v\in\mathbb R^2:a\left(\begin{array}{rr}1&-1\\-1&1\end{array}\right)+b\left(\begin{array}{cc}1&1\\1&1\end{array}\right)-\left(\begin{array}{cc}v_1&0\\0&v_2\end{array}\right)\ge0\right\}
\]
for any $a,b>0$ and
\[
\bar F\left(a,b\right)=\sup_{v\in\Omega_{a,b}}\left(F\left(v_1\right)+F\left(v_2\right)\right).
\]
Then we obtain
\begin{align*}
\frac{\partial Z}{\partial t}>&-\left|\sin\beta\right|\bar F\left(\frac{-\varphi^{\prime\prime}}{L\left|\sin\beta\right|},\frac{\left|\sin\beta\right|}{L\varphi}\right)\\
&+\varphi^\prime\left|2\beta\right|F\left(\frac{\left|2\beta\right|}\ell\right)+2\pi F\left(\frac{2\pi}L\right)\left(\varphi-\frac\ell L\varphi^\prime-\eta\frac{\partial\varphi}{\partial\tau}\right).
\end{align*}
To estimate the first term, we need the following technical lemma.
\begin{lemma}
For any $a,b>0$, we have
\[
\bar F\left(a,b\right)\le\frac{4\sqrt{ab}F\left(2\sqrt{ab}\right)}{\min\left\{2\max\left\{a,b\right\},\left(\sqrt a+\sqrt b\right)^2\right\}}.
\]
Consequently, by $\max\left\{a,b\right\}\ge b$,
\[
\bar F\left(a,b\right)\le2\sqrt{\frac ab}F\left(2\sqrt{ab}\right)\max\left\{1,2\left(1+\sqrt{\frac ab}\right)^{-2}\right\}.
\]
\end{lemma}
\begin{proof}
Since $\Omega_{a,b}=\Omega_{b,a}$, we can assume that $a<b$ without loss of generality, while the case $a=b$ is simpler:
\[
\Omega_{a,a}=\left(-\infty,2a\right]^2,\ \bar F\left(a,a\right)=2F\left(2a\right).
\]
Note that $\Omega_{a,b}$ is the unbounded convex region on and below the graph of the left branch of
\[
f\left(x\right)=\left(a+b\right)+\frac{\left(a-b\right)^2}{x-\left(a+b\right)},\ x<a+b,
\]
and is symmetric with respect to the diagonal line of the plane. Since the line $x+y=4a$ is tangent to the boundary of the convex domain $\Omega_{a,b}$ at $\left(2a,2a\right)$, we have $x+y\le4a$ for all $\left(x,y\right)\in\Omega_{a,b}$. Since $F$ is nondecreasing and odd, if $x+y\le0$, then
\[
F\left(x\right)+F\left(y\right)\le F\left(x\right)+F\left(-x\right)=0.
\]
We only need to consider the domain $\Omega_{a,b}\cap\left\{x+y\ge0\right\}$. Since the line $x+y=0$ intersects the boundary of $\Omega_{a,b}$ in exactly two points $\pm2\sqrt{ab}\left(1,-1\right)$, by the symmetry of $\Omega_{a,b}$ and the monotonicity of $f$, we have
\[
\Omega_{a,b}\cap\left\{x+y\ge0\right\}\subseteq\left[-2\sqrt{ab},2\sqrt{ab}\right]\times\left[-2\sqrt{ab},2\sqrt{ab}\right].
\]
The compactness of $\Omega_{a,b}\cap\left\{x+y\ge0\right\}$ and the monotonicity of $F$ imply that the supremum is attained at some boundary point $\left(x,y\right)$ with $y=f\left(x\right)$. When both $x$ and $y$ are positive, monotonicity of $\kappa^{-1}F\left(\kappa\right)$ gives
\[
F\left(x\right)+F\left(y\right)\le\left(x+y\right)\frac{F\left(2\sqrt{ab}\right)}{2\sqrt{ab}}\le\frac{2\sqrt{ab}}{b}F\left(2\sqrt{ab}\right).
\]
In the remaining case, interchange the coordinates if necessary so that $0\le-y<x\le2\sqrt{ab}$. Oddness, convexity on $\left[0,2\sqrt{ab}\right]$, and $y=f\left(x\right)$ give
\begin{align*}
F\left(x\right)+F\left(y\right)\le&\frac{F\left(2\sqrt{ab}\right)-F\left(-y\right)}{2\sqrt{ab}-\left(-y\right)}\left(x-\left(-y\right)\right)\\
\le&\frac{F\left(2\sqrt{ab}\right)}{2\sqrt{ab}+f\left(x\right)}\left(x+f\left(x\right)\right)
=F\left(2\sqrt{ab}\right)\frac{x+2\sqrt{ab}}{a+b+2\sqrt{ab}}\\
\le&F\left(2\sqrt{ab}\right)\frac{4\sqrt{ab}}{a+b+2\sqrt{ab}}.
\end{align*}
\end{proof}
Now, the lower bound for $\partial_tZ$ is given by
\begin{align*}
\frac{\partial Z}{\partial t}>&-2\mu\sqrt{-\varphi^{\prime\prime}\varphi}F\left(\sqrt{\frac{-4\varphi^{\prime\prime}}{L^2\varphi}}\right)+\varphi^\prime\left|2\beta\right|F\left(\frac{\left|2\beta\right|}\ell\right)\\
&+2\pi F\left(\frac{2\pi}L\right)\left(\varphi-\frac\ell L\varphi^\prime-\eta\frac{\partial\varphi}{\partial\tau}\right),
\end{align*}
where
\[
\mu=\max\left\{1,2\left(1+\frac{\sqrt{-\varphi^{\prime\prime}\varphi}}{\left|\sin\beta\right|}\right)^{-2}\right\}.
\]
Define a normalization $Q$ of $F$ by
\[
Q\left(v\right)=\frac{\sqrt v\,F\left(2\pi L^{-1}\sqrt v\right)}{F\left(2\pi L^{-1}\right)},\ v\ge0.
\]
Then
\[
\frac{\partial_tZ}{2\pi F\left(2\pi L^{-1}\right)}>-\mu Q\left(\frac{-\varphi^{\prime\prime}}{\pi^2\varphi}\right)\varphi+ Q\left(\left|\frac{\beta}{\pi z}\right|^2\right)z\varphi^\prime+\left(\varphi-z\varphi^\prime-\eta\frac{\partial\varphi}{\partial\tau}\right),
\]
with $z=\ell/L$. We will use the convexity of $Q$ to show that the right-hand side is nonnegative.
\begin{lemma}
The function $Q$ is convex and nondecreasing on $\left[0,+\infty\right)$ with $Q\left(0\right)=0$ and $Q\left(1\right)=1$. There is a choice $\eta_0>0$ such that for $0<z\le1/2$,
\[
R:=-\mu Q\left(\frac{-\varphi^{\prime\prime}}{\pi^2\varphi}\right)\varphi+Q\left(\left|\frac{\beta}{\pi z}\right|^2\right)z\varphi^\prime+\left(\varphi-z\varphi^\prime-\eta\frac{\partial\varphi}{\partial\tau}\right)\ge0.
\]
\end{lemma}
\begin{proof}
We start with the linear case $Q_0\left(v\right)=v$. The corresponding $R$ is given by
\[
R_0=\frac{\varphi^\prime}{\pi^2z}\left(\beta^2-\pi^2z^2\right)+\frac{\mu\varphi^{\prime\prime}}{\pi^2}+\varphi-\eta\frac{\partial\varphi}{\partial\tau}.
\]
Since
\[
\left|\frac{\beta}{\pi z}\right|=\frac1{\pi z}\arccos\frac{\cos\pi z}{\sqrt{1+\pi^{-2}\mathrm e^{-2\tau}\sin^2\pi z}}\ge1,
\]
we estimate the first term by convexity of $\left(\arccos x\right)^2$ as in \cite[Proof of Theorem~1]{Andrews-Bryan} or \cite[Lemma~3.15]{Andrews-Chow-Guenther-Langford}:
\begin{align*}
R_0\ge&\frac{2\left(\cos\pi z-\cos\beta\right)\varphi^\prime}{\pi\sin\pi z}+\frac{\mu\varphi^{\prime\prime}}{\pi^2}+\varphi-\eta\frac{\partial\varphi}{\partial\tau}\\
=&\mathrm e^\tau\tanh v\left[\left(\frac{2\cosh v}{1+\cosh v}-\mu\right)\frac{\mathrm e^{-2\tau}\cos^2\pi z}{\pi^2\cosh^2v}+\left(1-\eta\right)v\coth v+\eta-\mu\right],
\end{align*}
where $v=\mathrm e^{-\tau}\varphi$. Then it suffices to show
\[
\mu\le\frac{2\cosh v}{1+\cosh v},\ \mu\le\left(1-\eta\right)v\coth v+\eta.
\]
For the first inequality, recall that
\[
\frac{\sqrt{-\varphi^{\prime\prime}\varphi}}{\left|\sin\beta\right|}=\frac1{\cosh v}\sqrt{\frac v{\tanh v}}\ge\frac1{\cosh v}.
\]
Thus the definition of $\mu$ gives
\[
\mu\le\max\left\{1,2\left(1+\frac1{\cosh v}\right)^{-2}\right\}\le\frac{2\cosh v}{1+\cosh v}.
\]
For the second inequality, if $v\le1$, then
\[
\frac{\sqrt{-\varphi^{\prime\prime}\varphi}}{\left|\sin\beta\right|}\ge\frac1{\cosh v}\ge\frac1{\cosh 1}>\sqrt 2-1.
\]
Therefore $\mu=1\le\left(1-\eta\right)v\coth v+\eta$ since $v\coth v\ge1$. This covers every $\tau\ge0$ since $\tau\le-\log\left(\pi\sinh v\right)$. If $v>1$, by monotonicity of $x^{-1}\tanh x$,
\[
\frac\mu{v\coth v}\le\left(v\coth v\right)^{-1}\frac{2\cosh v}{1+\cosh v}=\frac2v\tanh\frac v2\le2\tanh\frac12<1.
\]
Then the inequality follows by choosing $\eta_0=1-2\tanh\frac12$. This proves $R_0\ge0$.

We now pass to general $Q$. The properties of $Q$ follow from direct computation and the convexity of $\kappa^{\gamma_1}F\left(\kappa^{\gamma_2}\right)$ with $\gamma_1=\gamma_2=1/2$. For simplicity, we introduce the notation
\[
A=\left|\frac{\beta}{\pi z}\right|^2,\ B=\frac{-\varphi^{\prime\prime}}{\pi^2\varphi},\ \lambda_1=\frac{z\varphi^\prime}{\mu\varphi},\ \lambda_2=\frac{\varphi-z\varphi^\prime-\eta\partial_\tau\varphi}{\mu\varphi}.
\]
By $R_0\ge0$, we have $B\le\lambda_1A+\lambda_2$. Since $\lambda_1+\lambda_2<\mu^{-1}\le1$, we have
\begin{align*}
\frac R{\mu\varphi}=&\lambda_1Q\left(A\right)+\lambda_2-Q\left(B\right)\ge\lambda_1Q\left(A\right)+\lambda_2-Q\left(\lambda_1A+\lambda_2\right)\\
\ge&\lambda_2-\lambda_2Q\left(1\right)-\left(1-\lambda_1-\lambda_2\right)Q\left(0\right)=0.
\end{align*}
\end{proof}
Now we obtain a contradiction $0\ge\partial_tZ>0$, which completes the proof of $Y>0$. Taking $\sigma_0=\tau_0/\eta_0\le0$, we have $\tau\left(t\right)\ge\sigma\left(t\right)$, so the monotonicity
of $\varphi$ yields the asserted chord-arc estimate and curvature bound in Theorem~\ref{thm:chord-arc}.
\subsection{Curvature Pinching and Regularity}
For any $x,y,q\in\mathbb R^2$ with $x\neq y$, the signed distance between $q$ and the perpendicular bisector of the chord from $x$ to $y$ is given by
\[
m_q\left(x,y\right)=\left\langle\frac{x+y}2-q,w\right\rangle=\frac{\left|y-q\right|^2-\left|x-q\right|^2}{2\left|x-y\right|},
\]
where $w$ is the unit vector pointing from $x$ to $y$. The following proposition concerns the monotonicity of the greatest distance from a fixed point to the perpendicular bisectors of the chords of curves evolving by a speed that is an odd, nondecreasing function of curvature.
\begin{proposition}
Assume that $F\in C^\infty\left(\mathbb R\right)$ is an odd and nondecreasing function and that $X\colon\Sigma\times\left[0,T\right)\to\mathbb R^2$ is a smooth family of embedded closed curves evolving by the curvature flow \eqref{flow}. Then for any $q\in\mathbb R^2$, the supremum $M_q\left(t\right)$ of $m_q$ over ordered pairs of distinct points of $\Sigma_t$ is nonincreasing.
\end{proposition}
\begin{proof}
Interchanging $x$ and $y$ changes the sign of $m_q$. Hence $M_q$ is also the supremum of $\left|m_q\right|$, which is symmetric in $x$ and $y$ and extends continuously to the diagonal by
\[
\left|m_q\right|\left(x,x,t\right)=\left|\left\langle x-q,\mathrm T\left(x\right)\right\rangle\right|.
\]

For $\left(x,t\right)\in\Sigma\times\left[0,T\right)$, the Taylor expansion
\[
m_q\left(x-s,x+s,t\right)=\left\langle x-q,\mathrm T\right\rangle-\partial_s\kappa\left\langle x-q,N\right\rangle\frac{s^2}6+o\left(s^2\right),\ s\to0+,
\]
gives
\[
\left.\left(\frac\partial{\partial t}-3F^\prime\left(\kappa\right)\frac{\partial^2}{\partial s^2}\right)\right|_{s=0+}m_q\left(x-s,x+s,t\right)=0.
\]

Now let $\left(x,y,t\right)$ be an off-diagonal spatial critical point of $m_q$. Let $\hat q=q+m_qw$ be the orthogonal projection of $q$ onto the perpendicular bisector of the chord connecting $x$ and $y$. Since the first spatial derivatives of $m_q$ vanish at $\left(x,y,t\right)$, we have
\[
-\left\langle\mathrm T_x,x-\hat q\right\rangle=0=\left\langle\mathrm T_y,y-\hat q\right\rangle,
\]
which implies that the normal lines at $x$ and $y$ both pass through $\hat q$. Since $x$ and $y$ are distinct points symmetric about the chord bisector, we have
\[
c:=\frac{\left\langle x-\hat q,N_x\right\rangle}{\left\langle y-\hat q,N_y\right\rangle}=-\frac{\left\langle w,N_x\right\rangle}{\left\langle w,N_y\right\rangle}=\pm1,
\]
with nonzero denominators. By direct computation, $\partial_tm_q=0=\left(\partial_x-c\partial_y\right)^2m_q$ if $\kappa_x=c\kappa_y$, and
\[
\left(\frac\partial{\partial t}-\frac{F\left(\kappa_x\right)-cF\left(\kappa_y\right)}{\kappa_x-c\kappa_y}\left(\frac\partial{\partial x}-c\frac\partial{\partial y}\right)^2\right)m_q=0
\]
if $\kappa_x\neq c\kappa_y$, where the operator is degenerate parabolic by oddness and monotonicity of $F$.

Applying the maximum principle to $\left|m_q\right|-\varepsilon t$ for $\varepsilon>0$ and letting $\varepsilon\to0$ yield the monotonicity of $M_q$.
\end{proof}
We now establish a curvature pinching estimate for curves whose length tends to zero.
\begin{theorem}\label{thm:pinching}
Assume that $F\in C^\infty\left(\mathbb R\right)$ is an odd and nondecreasing function which is positive and convex on $\left(0,+\infty\right)$ and that $X\colon\Sigma\times\left[0,T\right)\to\mathbb R^2$ is a smooth family of embedded closed curves evolving by the curvature flow \eqref{flow} with
\[
\lim_{t\to T}L\left(t\right)=0.
\]
Then the family converges to a point $p$, and there exist constants $C_1,C_2>0$ depending only on the initial curve such that
\[
\left|X-p-\frac L{2\pi}N\right|\le C_1L^3,\ \left|\frac{\kappa L}{2\pi}-1\right|\le C_2L.
\]
\end{theorem}
\begin{proof}
Comparison with supporting lines gives nested convex hulls, whose diameters are at most $L$. Then the solution converges to a point $p$. Since $L$ is strictly decreasing, each length in $\left(0,L\left(0\right)\right]$ is attained exactly once. By the chord-arc estimate of Theorem~\ref{thm:chord-arc}, there exists $C_0>0$ depending only on the initial curve such that
\[
\kappa^2\le\frac{4\pi^2}{L^2}+C_0,\ \ell\le C_0d.
\]
Set
\[
\bar X=\frac1L\int_{\Sigma_t}X\mathrm ds,\ U=2\pi\left(X-\bar X\right)-LN.
\]
The arclength mean of $U$ is zero, since the integral of the unit normal vector is zero. Using $\partial_sU=\left(2\pi-\kappa L\right)\mathrm T$, we have
\begin{align*}
\left\|U\right\|_\infty\le&\int_{\Sigma_t}\left|2\pi-\kappa L\right|\mathrm ds
=2\int_{\Sigma_t}\left(\kappa L-2\pi\right)_+\mathrm ds\\
\le&2L\left(\sqrt{4\pi^2+C_0L^2}-2\pi\right)\le\frac{C_0L^3}{2\pi}.
\end{align*}
Fix an arbitrary time $t\in\left[0,T\right)$. Integrating $\partial_s\left|X-\bar X\right|^2=\pi^{-1}\left\langle U,\mathrm T\right\rangle$ and using $\ell\le C_0d$ give
\[
M_{\bar X\left(t\right)}\left(t\right)\le\left\|U\right\|_\infty\sup_{x\ne y}\frac{\ell}{2\pi d}
\le\frac{C_0}{2\pi}\left\|U\right\|_\infty .
\]
If $\bar X\left(t\right)\neq p$, let $e$ be the unit vector pointing from $\bar X\left(t\right)$ to $p$. Then for any $\tau\in\left[t,T\right)$, the tangent map of the embedded closed curve is surjective, so there exists $x_\tau\in\Sigma$ with $\mathrm T\left(x_\tau,\tau\right)=e$. The corresponding diagonal limit gives
\[
M_{\bar X\left(t\right)}\left(t\right)\ge M_{\bar X\left(t\right)}\left(\tau\right)\ge\left\langle X\left(x_\tau,\tau\right)-\bar X\left(t\right),e\right\rangle\to\left|p-\bar X\left(t\right)\right|,
\]
as $\tau\to T$. Thus $\left|p-\bar X\left(t\right)\right|\le M_{\bar X\left(t\right)}\left(t\right)$, which also holds when $\bar X\left(t\right)=p$, and the center estimate follows:
\[
\frac1{L^3}\left|X-p-\frac L{2\pi}N\right|=\frac1{L^3}\left|\frac U{2\pi}+\bar X-p\right|\le\frac{C_0^2+C_0}{4\pi^2}=:C_1.
\]

It remains to prove the lower curvature bound. Writing $X-p=u\mathrm T+vN$, we obtain
\[
\left|u\right|\le C_1L^3,\ \left|v-\frac L{2\pi}\right|\le C_1L^3.
\]
We claim that there exist $0<L_*\le L\left(0\right)$, $0<\eta_*<1/2$, and $C_*>0$, depending only on the initial curve, such that
\[
\left|u\left(x_1,t\right)-u\left(x_2,t\right)\right|\le C_*\left|\det\left(X\left(x_1,t\right)-p,X\left(x_2,t\right)-p\right)\right|
\]
on the domain
\[
\Omega^{t_*,\eta_*}=\left\{\left(x_1,x_2,t\right)\in\Sigma\times\Sigma\times\left[t_*,T\right):0<\tilde\ell\left(x_1,x_2,t\right)\le\eta_*L\left(t\right)\right\},
\]
where $t_*$ is the unique time with $L\left(t_*\right)=L_*$. Once the claim holds, divide by $\ell$ and send $x_1$ and $x_2$ to the same point to obtain
\[
\left|\frac{\partial u}{\partial s}\right|\le C_*\left|v\right|,\text{ on }\Sigma\times\left[t_*,T\right).
\]
By the definition of $u$,
\[
\frac{\kappa L}{2\pi}-1=-\frac{\partial u}{\partial s}+\kappa\left(\frac L{2\pi}-v\right).
\]
Treating the cases before and after time $t_*$ separately, we obtain the bound:
\[
\sup\frac1L\left|\frac{\kappa L}{2\pi}-1\right|\le\frac1{L_*}\max_{\Sigma\times\left[0,t_*\right]}\left|\frac{\kappa L}{2\pi}-1\right|+C_*\sup\frac{\left|v\right|}L+\sup\frac{\left|\kappa\right|}L\left|\frac L{2\pi}-v\right|,
\]
which admits an upper bound $C_2$ depending only on $C_*$, $L_*$, $C_0$, $C_1$, and $L\left(0\right)$.

We prove the claim by the maximum principle. Consider the two-point function
\[
Z\left(x_1,x_2,t\right)=\det\left(X\left(x_1,t\right)-p,X\left(x_2,t\right)-p\right)-ad\left(x_1,x_2,t\right)^2
\]
with $a>0$. Applying the operator $\mathcal L=\partial_t-F^\prime_1\partial_1^2-F^\prime_2\partial_2^2$ with $F^\prime_i=F^\prime\left(\kappa_i\right)$ to $Z$ yields
\begin{align*}
\mathcal LZ=&2aF^\prime_1+\left(\kappa_1F^\prime_1-F_1\right)\left(u_1-\left\langle X_1-X_2,\mathrm T_1+2aN_1\right\rangle\right)\\
&+2aF^\prime_2+\left(\kappa_2F^\prime_2-F_2\right)\left(-u_2+\left\langle X_1-X_2,-\mathrm T_2+2aN_2\right\rangle\right),
\end{align*}
where we use subscripts $i=1,2$ to denote evaluation at $\left(x_i,t\right)$. By oddness and convexity of $F$,
\[
\left|\kappa_iF^\prime_i-F_i\right|\le\left|\kappa_iF^\prime_i\right|\le F^\prime_i\sqrt{\frac{4\pi^2}{L^2}+C_0}.
\]
Then
\[
\mathcal LZ\ge\left(2a-\left(C_1L^2+\left(2a+1\right)\frac dL\right)\sqrt{4\pi^2+C_0L^2}\right)\left(F^\prime_1+F^\prime_2\right).
\]
The derivative
\[
\partial_2Z=v_2+\left\langle X_1-X_2,N_2+2a\mathrm T_2\right\rangle
\]
implies that
\[
Z\ge\tilde\ell\left(\min_{\Sigma_t}v-\frac{2a+1}2\tilde\ell\right)\ge\tilde\ell L\left(\frac 1{2\pi}-C_1L^2-\frac{2a+1}2\frac{\tilde\ell}L\right).
\]
Choose $\eta_*<1/2$ and $L_*$ sufficiently small, depending only on $a$, $C_0$, $C_1$, and $L\left(0\right)$, so that
\[
\mathcal LZ\ge a\left(F^\prime_1+F^\prime_2\right),\ Z\ge\frac{\ell L}{4\pi},\text{ on }\Omega^{t_*,\eta_*}.
\]

Applying $\mathcal L$ to $u_1-u_2$ yields
\[
\left|\mathcal L\left(u_1-u_2\right)\right|=\left|F^\prime_1\kappa_1^2u_1-F^\prime_2\kappa_2^2u_2\right|\le \left(F^\prime_1+F^\prime_2\right)\sup\kappa^2\left|u\right|.
\]
On the bottom of $\Omega^{t_*,\eta_*}$,
\[
\left|u_1-u_2\right|\le\ell\max_{\Sigma_{t_*}}\left|\partial_su\right|=\ell\max_{\Sigma_{t_*}}\left|1-\kappa v\right|\le\frac{4\pi Z}{L_*}\sup\left|1-\kappa v\right|.
\]
On the side of $\Omega^{t_*,\eta_*}$,
\[
\left|u_1-u_2\right|\le2C_1L^3\le\frac{8\pi C_1}{\eta_*}LZ.
\]
Both $\left|u_1-u_2\right|$ and $Z$ vanish on the diagonal. Applying the maximum principle gives
\[
\sup_{\Omega^{t_*,\eta_*}}\frac{\left|u_1-u_2\right|}{\left|Z\right|}\le\frac1a\sup\kappa^2\left|u\right|+\frac{4\pi}{L_*}\sup\left|1-\kappa v\right|+\frac{8\pi C_1}{\eta_*}L_*,
\]
which admits an upper bound $C_*$ depending only on $a$, $\eta_*$, $L_*$, $C_0$, $C_1$, and $L\left(0\right)$.
\end{proof}
Now we derive spatial and temporal moduli of continuity of the derivative of the unit tangent.
\begin{theorem}\label{thm:regularity}
Assume that $F\in C^\infty\left(\mathbb R\right)$ is an odd and strictly increasing function and that $X\colon\Sigma\times\left[0,t_0\right]\to\mathbb R^2$ is a smooth family of embedded closed curves evolving by the curvature flow \eqref{flow} with curvature bound $\left|\kappa\right|\le K$. Then we have
\[
\left\|\partial_sF\left(\kappa\right)\right\|_{L^\infty\left(\Sigma_t\right)}\le Q\left(t\right)
\]
with
\[
Q\left(t\right)=\left(\left\|\partial_sF\left(\kappa\right)\right\|_{L^\infty\left(\Sigma_0\right)}^2+K^2F\left(K\right)^2\right)^{1/2}\,\mathrm e^{KF\left(K\right)t}.
\]
Consequently, the spatial modulus of continuity of curvature is given by
\[
\left|\kappa\left(x,t\right)-\kappa\left(y,t\right)\right|\le\omega^K_F\left(Q\left(t\right)\ell\left(x,y,t\right)\right)
\]
with
\[
\omega^K_F\left(r\right)=\max\left\{\left|v-z\right|:v,z\in\left[-K,K\right],\left|F\left(v\right)-F\left(z\right)\right|\le r\right\}.
\]
For any fixed coordinate $u$ on $\Sigma$, $\left|\partial_uX\right|$ and $\partial_u\mathrm T$ admit a space-time modulus of continuity given by
\[
\omega\left(r\right)=Cr+C\omega^K_F\left(Cr\right)+C\inf_{0<h<1/2}\left(\omega^K_F\left(Ch\right)+h+h^{-1}r\right),
\]
for $C>0$ depending only on $t_0,K,F\left(K\right),\omega^K_F,Q\left(t_0\right)$, the choice of $u$, and the initial curve.
\end{theorem}
\begin{proof}
Set $q=\partial_sF\left(\kappa\right)$ and recall that
\[
\partial_t\kappa=\partial_sq+\kappa^2F\left(\kappa\right)=\frac1{2q}\left(\partial_s\left(q^2\right)+2q\kappa^2F\left(\kappa\right)\right),
\]
when $q\neq0$. We modify $q^2$ by adding a nonnegative term as follows:
\[
v=q^2+2\int_0^\kappa z^2F\left(z\right)F^\prime\left(z\right)\mathrm dz,
\]
which yields $\partial_sv=2q\partial_t\kappa$. Then the evolution equation for $v$ when $q\neq0$ is
\[
\partial_tv-\partial_s\left(F^\prime\left(\kappa\right)\partial_sv\right)=2q^2\kappa F\left(\kappa\right)+2F^\prime\left(\kappa\right)\left(\kappa^2F\left(\kappa\right)-\partial_sq\right)\frac{\partial_sv}{2q}.
\]
At a spatial maximum of $v$ with $q\neq0$, we have
\[
\partial_tv-\partial_s\left(F^\prime\left(\kappa\right)\partial_sv\right)=2q^2\kappa F\left(\kappa\right)\le2KF\left(K\right)v.
\]
At a spatial maximum of $v$ with $q=0$, we have
\[
v\le K^2\int_0^K2F\left(z\right)F^\prime\left(z\right)\mathrm dz=K^2F\left(K\right)^2.
\]
Comparison with $Q\left(t\right)^2$ proves the gradient estimate of $F\left(\kappa\right)$, and the estimate for the spatial modulus of continuity of $\kappa$ follows.

In a fixed coordinate $u$, $\log\left|\partial_uX\right|$ is uniformly bounded and is $KF\left(K\right)$-Lipschitz in time since
\[
\frac\partial{\partial t}\log\left|\partial_uX\right|=-\kappa F\left(\kappa\right).
\]
Using
\[
\left|\partial_uX\left(u,t\right)\right|=\left|\partial_uX_0\left(u\right)\right|\exp\left(-\int_0^t\kappa\left(u,\tau\right)F\left(\kappa\left(u,\tau\right)\right)\mathrm d\tau\right),
\]
we obtain the spatial modulus of continuity of $\left|\partial_uX\right|$, given by $Cr+C\omega^K_F\left(Cr\right)$.

The spatial modulus of continuity of $\partial_u\mathrm T$ has the same form since $\partial_u\mathrm T=-\left|\partial_uX\right|\kappa N$ and $\left|\partial_uN\right|\le\left|\partial_uX\right|\left|\kappa\right|$. For $0\le t_1\le t_2\le t_0$, by $\left|\partial_t\mathrm T\right|=\left|q\right|$, the fundamental theorem of calculus, and the triangle inequality, we have
\begin{align*}
&\left|\partial_u\mathrm T\left(u,t_1\right)-\partial_u\mathrm T\left(u,t_2\right)\right|\\
\le&\frac1h\left|\mathrm T\left(u+h,t_2\right)-\mathrm T\left(u+h,t_1\right)\right|+\frac1h\left|\mathrm T\left(u,t_2\right)-\mathrm T\left(u,t_1\right)\right|\\
&+\sum_{i=1,2}\left|\partial_u\mathrm T\left(u,t_i\right)-\frac1h\int_0^h\partial_u\mathrm T\left(u+\zeta,t_i\right)\mathrm d\zeta\right|\\
\le&Ch^{-1}\left|t_2-t_1\right|+\sum_{i=1,2}\sup_{\left|u_1-u_2\right|\le h}\left|\partial_u\mathrm T\left(u_1,t_i\right)-\partial_u\mathrm T\left(u_2,t_i\right)\right|\\
\le&Ch^{-1}\left|t_2-t_1\right|+Ch+C\omega^K_F\left(Ch\right).
\end{align*}
The result follows by taking the infimum over $0<h<1/2$.
\end{proof}
We give an estimate of a time interval in terms of the curve lengths at the two endpoint times.
\begin{proposition}\label{prop:time-length}
Assume that $F\in C^\infty\left(\mathbb R\right)$ is an odd and nondecreasing function which is positive and convex on $\left(0,+\infty\right)$ and that $X\colon\Sigma\times\left[0,T\right)\to\mathbb R^2$ is a smooth family of embedded closed curves evolving by the curvature flow \eqref{flow}. Then for $0\le t_1\le t_2<T$,
\[
t_2-t_1\le\int_{L\left(t_2\right)}^{L\left(t_1\right)}\frac{1}{2\pi F\left(2\pi u^{-1}\right)}\mathrm du.
\]
If $\kappa^2\le4\pi^2L^{-2}+C_0$ on $\Sigma\times\left[0,T\right)$, then
\[
t_2-t_1\ge\int_{L\left(t_2\right)}^{L\left(t_1\right)}\frac{1}{\sqrt{4\pi^2+C_0u^2}\,F\left(\sqrt{4\pi^2u^{-2}+C_0}\right)}\mathrm du.
\]
\end{proposition}
\begin{proof}
Since $\kappa F\left(\kappa\right)$ is even and convex, Jensen's inequality gives
\[
-\frac{\partial L}{\partial t}=\int_{\Sigma_t}\kappa F\left(\kappa\right)\,\mathrm ds\ge2\pi F\left(\frac{2\pi}L\right).
\]
Under the stated curvature bound, monotonicity gives
\[
-\frac{\partial L}{\partial t}=\int_{\Sigma_t}\kappa F\left(\kappa\right)\,\mathrm ds\le\sqrt{4\pi^2+C_0L^2}F\left(\sqrt{\frac{4\pi^2}{L^2}+C_0}\right).
\]
The two time bounds follow by substituting the estimates for $-L^\prime$ into the change-of-variables formula, where $t\left(u\right)$ denotes the time at which $L=u$:
\[
t_2-t_1=\int_{L\left(t_2\right)}^{L\left(t_1\right)}\frac{\mathrm du}{-L^\prime\left(t\left(u\right)\right)},\ 0\le t_1\le t_2<T.
\]
\end{proof}
\subsection{Round-Point Convergence}
To construct the flow for a continuous speed $F$ that is convex on $\left(0,+\infty\right)$, we approximate $F$ by smooth speeds with positive derivative whose inverses share a common modulus of continuity on bounded curvature intervals.
\begin{lemma}\label{lem:speed-approximation}
Assume that $F\in C\left(\mathbb R\right)$ is an odd and nondecreasing function which is positive and convex on $\left(0,+\infty\right)$. Then there exists a sequence of smooth odd functions $F_j$ converging locally uniformly to $F$ such that $F_j\ge F$ and $F_j^{\prime\prime}\ge0$ on $\left[0,+\infty\right)$, and $F_j^\prime\ge j^{-1}$ on $\mathbb R$. For each $K>0$, the derivatives $F_j^\prime$ are uniformly bounded on $\left[-K,K\right]$, and the inverse moduli satisfy
\[
\omega_{F_j}^K\left(r\right)\le2F^{-1}\left(\frac r2\right),\ r\ge0.
\]
\end{lemma}
\begin{proof}
Choose an even nonnegative function $\eta\in C_c^\infty\left(-1,1\right)$ with integral one, nonincreasing on $\left[0,\infty\right)$. Set
\[
F_j\left(\kappa\right)=\frac\kappa j+\int_{\mathbb R}j\eta\left(jx\right)F\left(\kappa-x\right)\mathrm dx.
\]
Then $F_j$ is smooth and odd, converges locally uniformly to $F$, and satisfies $F_j^\prime\ge j^{-1}$.

We claim that for any $\kappa,x\ge0$,
\[
F\left(\kappa+x\right)+F\left(\kappa-x\right)-2F\left(\kappa\right)\ge0.
\]
For $x\le\kappa$, it follows from midpoint convexity. For $x>\kappa$, convexity on $\left[0,x+\kappa\right]$ and $F\left(0\right)=0$ give
\[
F\left(x-\kappa\right)+2F\left(\kappa\right)\le\frac{x-\kappa+2\kappa}{x+\kappa}F\left(x+\kappa\right)=F\left(x+\kappa\right).
\]
The claim follows by oddness. Hence, by evenness and monotonicity of $\eta$,
\begin{align*}
&F_j\left(\kappa+x\right)+F_j\left(\kappa-x\right)-2F_j\left(\kappa\right)\\
=&\int_0^{+\infty}j\left(\eta\left(j\left|\kappa-y\right|\right)-\eta\left(j\left(\kappa+y\right)\right)\right)\left(F\left(y+x\right)+F\left(y-x\right)-2F\left(y\right)\right)\mathrm dy\ge0,
\end{align*}
and
\[
F_j\left(\kappa\right)-\frac\kappa j=\int_0^{+\infty}j\eta\left(jx\right)\left(F\left(\kappa+x\right)+F\left(\kappa-x\right)\right)\mathrm dx\ge F\left(\kappa\right).
\]

For each $K>0$, by oddness and convexity of $F_j$ on $\left[0,+\infty\right)$,
\[
\sup_{\left[-K,K\right]}F_j^\prime=F_j^\prime\left(K\right)\le F_j\left(K+1\right)-F_j\left(K\right),
\]
which is uniformly bounded by local uniform convergence.

Finally, by oddness and $F_j\left(\kappa+x\right)+F_j\left(\kappa-x\right)-2F_j\left(\kappa\right)\ge0$ for $\kappa,x\ge0$,
\[
\left|F_j\left(a\right)-F_j\left(b\right)\right|\ge2F_j\left(\frac{\left|a-b\right|}2\right),\ a,b\in\mathbb R.
\]
Consequently,
\[
\omega^K_{F_j}\left(r\right)\le2F_j^{-1}\left(\frac r2\right)\le2F^{-1}\left(\frac r2\right),\ r\ge0,
\]
where $F^{-1}$ is well defined. Indeed, for $0<x<y$, convexity and $F\left(0\right)=0$ give $F\left(y\right)\ge x^{-1}yF\left(x\right)>F\left(x\right)$. With $x$ fixed, the same bound gives $F\left(y\right)\to+\infty$ as $y\to+\infty$. Continuity and oddness now give a bijection of $\mathbb R$.
\end{proof}
We now prove existence and round-point convergence of the solution.
\begin{theorem}
Assume that $F\in C\left(\mathbb R\right)$ is an odd and nondecreasing function which is positive and convex on $\left(0,+\infty\right)$. Then the curvature flow \eqref{flow} from any smooth embedded closed curve admits a unique maximal solution. Each slice admits a $C^2$ arclength parametrization and the solution contracts to a point $p$ uniformly at a finite time. After translation by $-p$, rescaling to length $2\pi$, and time-dependent reparameterization, the curve converges in $C^2$ to the unit circle about the origin. If $F$ is smooth on $\left(0,+\infty\right)$ and for each positive integer $k$,
\[
\sup_{\kappa\ge1}\frac{\left|\partial^{k+1}F\left(\kappa\right)\right|}{F^\prime\left(\kappa\right)}\le D_k<+\infty,
\]
the convergence is smooth.
\end{theorem}
\begin{proof}
Let $F_j$ be the smooth approximations of $F$ given by Lemma~\ref{lem:speed-approximation}, and $X_j\colon\Sigma\times\left[0,T_j\right)\to\mathbb R^2$ be the unique maximal solution of the corresponding curvature flow starting from the given initial curve. Since we have the uniform curvature estimate $\kappa_j^2\le4\pi^2L_j^{-2}+C_0$ by Theorem~\ref{thm:chord-arc} and the uniform upper bound for $T_j$ given in Proposition~\ref{prop:time-length}, $L_j$ converges to $0$ as $t\to T_j$ by long-time existence. Let $t_{j,n}\in\left[0,T_j\right)$ be the time with $L_j\left(t_{j,n}\right)=2^{-n}L\left(0\right)$. We may pass to a diagonal subsequence along which $t_{j,n}$ converges to some $t_n$ as $j\to+\infty$, with $\left\{t_n\right\}$ strictly increasing, by Proposition~\ref{prop:time-length} and local uniform boundedness of $F_j$. Let $T$ be the limit of $t_n$ as $n\to+\infty$.

For any $n\in\mathbb N$, $\left[0,t_{j,n+1}\right]$ contains a common time interval $\left[0,t_n\right]$ when $j$ is large enough. On the common time interval, Lemma~\ref{lem:speed-approximation} gives uniform bounds for the initial speed gradients and a common inverse modulus, and Theorem~\ref{thm:regularity} therefore gives a uniform bound for $\partial_sF_j\left(\kappa_j\right)$ and common space-time moduli for $\left|\partial_uX_j\right|$ and $\partial_u\mathrm T_j$. The identities
\[
\partial_t\log\left|\partial_uX_j\right|=-\kappa_jF_j\left(\kappa_j\right),\ \kappa_j=-\left|\partial_uX_j\right|^{-1}\langle\partial_u\mathrm T_j,N_j\rangle,
\]
and the Arzel\`a--Ascoli theorem allow us to pass to a diagonal subsequence to obtain a solution $X\colon\Sigma\times\left[0,T\right)\to\mathbb R^2$ to \eqref{flow}, whose slices are $C^2$ embedded curves and whose length tends to $0$. By Proposition~\ref{prop:time-length}, the extinction time $T$ is finite.

We prove uniqueness by comparison with parallel curves. On each compact
time interval before extinction, the curvature bound and the chord-arc
estimate give
\[
\left|\left\langle y-x,N_x\right\rangle\right|
\le C\ell^2\le Cd^2
\]
for any two points $x,y$ on the same curve. Hence, for sufficiently
small $|r|$, $X$ is the unique nearest point to $X+rN_X$. Let $\rho$ denote the signed distance to the evolving curve, positive
on the exterior. By uniqueness of the nearest point, differentiating
the squared distance at a fixed spatial point gives $\rho_t\left(X+rN,t\right)=F\left(\kappa\right)$ for $r\ne0$. Thus the parallel curve $\rho=r\left(t\right)$ has outward
normal velocity $r'-F\left(\kappa\right)$ and curvature $\kappa_r=\frac{\kappa}{1+r\kappa}$. Since $F$ is locally Lipschitz, we have $\left|F\left(\kappa_r\right)-F\left(\kappa\right)\right|\le C|r|$. Taking $r_\pm=\pm\varepsilon\mathrm e^{Bt}$ with $B>C$ therefore gives
strict outer and inner barriers. By comparison, any solution with the
same initial data remains between these parallel curves. Letting
$\varepsilon\to0$ gives uniqueness of the evolving curves.

The extinction points $p_j$ lie in the convex hull of the initial curve. Let $p$ be the limit after passing to a subsequence. The constants in Theorem~\ref{thm:pinching} depend only on the initial curve, so passage to the limit gives
\[
\left|X-p-\frac L{2\pi}N\right|\le C_1L^3,\ \left|\frac{\kappa L}{2\pi}-1\right|\le C_2L.
\]
Thus the solution converges uniformly to $p$ and converges to the unit circle in $C^2$ after centering at $p$ and rescaling to length $2\pi$.

Finally, assume the stated derivative bounds on $F$. Write $\lambda=2\pi/L$. The pinching
estimate gives $\left|\kappa-\lambda\right|\le C$. Since $\lambda\to\infty$
at extinction, the curve is eventually strictly convex and smooth. We use the outward normal angle $\theta$ and
write $\operatorname{ave}$ for the average over $0\le\theta\le2\pi$.

Fix a sufficiently late time $t_0$ and set
\[
 \tau\left(t\right)
 =\int_{t_0}^t\lambda\left(s\right)^2
                 F'\left(\lambda\left(s\right)\right)\,\mathrm ds .
\]
By the derivative bound on $F$,
$\left|\left(\log F'\right)'\right|\le D_1$. Integrating this bound between
$\lambda$ and $\kappa$, and then using the mean value theorem, gives
\[
 c\le\frac{F'\left(\kappa\right)}{F'\left(\lambda\right)}\le C,
 \qquad
 \left|F\left(\kappa\right)-F\left(\lambda\right)\right|
     \le C F'\left(\lambda\right).
\]
The length evolution gives
$\lambda_t=\lambda^2\operatorname{ave}\left(F\left(\kappa\right)\right)$.
Since $F\left(\lambda\right)\le\lambda F'\left(\lambda\right)$ by convexity,
\[
 0<\frac{\mathrm d}{\mathrm d\tau}\log\lambda
   =\frac{\operatorname{ave}\left(F\left(\kappa\right)\right)}
          {\lambda F'\left(\lambda\right)}
   \le 1+\frac C\lambda .
\]
Thus $\tau\to\infty$ at extinction.

Define
\[
 z=\lambda-\frac{\lambda^2}{\kappa}
   =\frac{\lambda}{\kappa}\left(\kappa-\lambda\right).
\]
Pinching gives $\left|z\right|\le C$. The advantage of this quantity is
that its angular mean is exactly zero. Indeed, the radius of curvature
$1/\kappa$ has mean $L/\left(2\pi\right)=1/\lambda$.

At each fixed $\tau$, write $\lambda=\lambda\left(\tau\right)$ and define
a function of a scalar variable $\xi$ by
\[
 H\left(\tau,\xi\right)
   =\frac{F\left(\dfrac{\lambda^2}{\lambda-\xi}\right)
               -F\left(\lambda\right)}{F'\left(\lambda\right)}
 \qquad \left(\xi<\lambda\right).
\]
We use $H_\xi$ for its derivative in $\xi$. Since
$\lambda^2/\left(\lambda-z\right)=\kappa$, substitution gives
\[
 H\left(\tau,z\right)
   =\frac{F\left(\kappa\right)-F\left(\lambda\right)}{F'\left(\lambda\right)},
 \qquad
 H_\xi\left(\tau,z\right)
   =\left(\frac{\kappa}{\lambda}\right)^2
      \frac{F'\left(\kappa\right)}{F'\left(\lambda\right)}\in\left[c,C\right].
\]
In particular $H\left(\tau,0\right)=0$ and
$\left|H\left(\tau,z\right)\right|\le C\left|z\right|$.
All positive-order $\xi$-derivatives of $H$ are uniformly bounded on each
fixed bounded interval in $\xi$ at late times. To see this, observe that
$\lambda^2/\left(\lambda-\xi\right)$ differs from $\lambda$ by a bounded
amount there and has bounded derivatives in $\xi$ of every positive order.
The assertion follows by the chain rule and the derivative bounds on $F$.

At fixed normal angle the radius satisfies
\[
 \partial_t\left(\frac1\kappa\right)
   =-\partial_\theta^2 F\left(\kappa\right)-F\left(\kappa\right).
\]
Differentiating the definition of $z$ and using the length evolution yields
\[
 z_\tau
 =\partial_\theta^2 H\left(\tau,z\right)
   +H\left(\tau,z\right)-\operatorname{ave}\left(H\left(\tau,z\right)\right)
   +2\left(\log\lambda\right)_\tau z . \tag{*}\label{eq:smooth-radius-error}
\]
Here the angular derivatives act on the composite function
$\theta\mapsto H\left(\tau,z\left(\theta,\tau\right)\right)$.

The earlier estimate $\kappa^2\le\lambda^2+C_0$ gives $z\le C/\lambda$.
Since the mean of $z$ is zero, its positive and negative parts have equal
integrals. Hence
\[
 \left\|z\right\|_1=2\int_0^{2\pi}z_+\,\mathrm d\theta\to0,
 \qquad
 \left\|z\right\|_2^2\le\left\|z\right\|_\infty\left\|z\right\|_1\to0 .
\]
To pass from $L^2$ to uniform convergence, multiply
\eqref{eq:smooth-radius-error} by $z$ and integrate over the circle.
The average term drops out, and integration by parts in the diffusion
term gives
\[
 \frac12\frac{\mathrm d}{\mathrm d\tau}\left\|z\right\|_2^2
       +c\left\|z_\theta\right\|_2^2
 \le C\left\|z\right\|_2^2 .
\]
Integrating over $\left[\tau-1,\tau\right]$ shows that the integral of
$\left\|z_\theta\right\|_2^2$ on this interval tends to zero. Choose
$s_\tau$ in the interval where this quantity is at most its average.
Since $z$ has mean zero, the fundamental theorem of calculus gives
\[
 \left\|z\left(\cdot,s_\tau\right)\right\|_\infty
 \le \sqrt{2\pi}\left\|z_\theta\left(\cdot,s_\tau\right)\right\|_2
 \longrightarrow0 .
\]
At a spatial maximum or minimum, $z_\theta=0$, so the diffusion term in
\eqref{eq:smooth-radius-error} reduces to $H_\xi\left(\tau,z\right)z_{\theta\theta}$.
The other terms are bounded by $C\left\|z\right\|_\infty$. The maximum
principle therefore gives, since $\tau-s_\tau\le1$,
\[
 \left\|z\left(\cdot,\tau\right)\right\|_\infty
 \le\mathrm e^C\left\|z\left(\cdot,s_\tau\right)\right\|_\infty\longrightarrow0 .
\]

Write $E_m=\left\|\partial_\theta^m z\right\|_2^2$. We have proved
$E_0\to0$. For each fixed $m\ge1$ we will show that, at sufficiently late
times,
\[
 E_m'+cE_{m+1}\le C_m E_m .
\]
Differentiate \eqref{eq:smooth-radius-error} $m$ times in $\theta$,
multiply by $\partial_\theta^m z$, and integrate the diffusion term
by parts once. The leading term is
\[
 -\int_0^{2\pi} H_\xi\left(\tau,z\right)
            \left|\partial_\theta^{m+1}z\right|^2\,\mathrm d\theta
 \le -cE_{m+1}.
\]
In the chain rule for $\partial_\theta^{m+1}H\left(\tau,z\right)$, every
remaining term contains at least two differentiated factors of $z$. To
estimate such products, let $j_1+\cdots+j_\ell=k$ with every $j_i\ge1$.
H\"older's inequality with exponents $2k/j_i$ and one-dimensional
Gagliardo--Nirenberg interpolation give
\[
 \left\|\prod_{i=1}^{\ell}\partial_\theta^{j_i}z\right\|_2
 \le C_k\left\|z\right\|_\infty^{\ell-1}
          \left\|\partial_\theta^k z\right\|_2 .
\]
For $k=m+1$ and $\ell\ge2$, the factor
$\left\|z\right\|_\infty^{\ell-1}$ tends to zero. The sum of these terms
in the energy identity is therefore bounded by $cE_{m+1}/2$ at late times.
For $k=m$, the same inequality gives
$\left\|\partial_\theta^m H\left(\tau,z\right)\right\|_2\le C_m E_m^{1/2}$,
which bounds the lower order terms. This proves the claimed estimate after
adjusting the constants.

Finally, interpolation and Poincar\'e's inequality on the circle give
\[
 E_m\le\varepsilon E_{m+1}+C_{m,\varepsilon}E_0,
 \qquad E_m\le E_{m+1}.
\]
Choosing $\varepsilon$ small in the energy estimate gives
$E_m'+c' E_m\le C'_m E_0$. Since $E_0\to0$, integration gives $E_m\to0$
for every $m$. Sobolev embedding on the circle now gives
$z\left(\cdot,\tau\right)\to0$ in every $C^m$ norm.

To return to the curve, use
\[
 \partial_\theta\left(\lambda\left(X-p\right)\right)
   =\frac{\lambda}{\kappa}\,\mathrm T
   =\left(1-\frac z\lambda\right)\mathrm T
   \longrightarrow \mathrm T=\partial_\theta N
   \quad\text{in every }C^m\text{ norm}.
\]
The center estimate already gives $\lambda\left(X-p\right)\to N$ uniformly.
Thus the curves centered at $p$ and rescaled to length $2\pi$ converge
smoothly to the unit circle.
\end{proof}
Applying the preceding theorem to the signed power speed with $\alpha\ge1$ establishes the main theorem in this range.
\begin{corollary}
For $\alpha\ge1$, the signed power flow \eqref{power} from any smooth embedded closed curve admits a unique maximal solution. Each slice admits a $C^{2,1/\alpha}$ arclength parametrization and is smooth near points with nonzero curvature at positive time. The H\"older exponent $1/\alpha$ of the curvature is optimal on a set of times of positive measure for $\alpha>1$ and nonconvex initial data. The solution contracts to a point $p$ uniformly at a finite time $T$. After a time-dependent reparametrization, the rescaled curve
\[
\frac{X-p}{\left(\left(1+\alpha\right)\left(T-t\right)\right)^{1/\left(1+\alpha\right)}}
\]
converges smoothly to the unit circle about the origin.
\end{corollary}
\begin{proof}
For $F\left(\kappa\right)=\operatorname{sgn}\left(\kappa\right)\left|\kappa\right|^\alpha$ with $\alpha\ge1$, the hypotheses of the preceding theorem hold with
\[
\lim_{\kappa\to+\infty}\frac{\left|\partial^{k+1}F\left(\kappa\right)\right|}{F^\prime\left(\kappa\right)}=0.
\]
Thus the solution is unique, contracts uniformly to a point $p$ at a finite time $T$, and converges smoothly to the unit circle after centering at $p$ and rescaling to length $2\pi$.

On every compact time interval before $T$, Theorem~\ref{thm:regularity} gives a uniform bound for $\partial_sF_j\left(\kappa_j\right)$ along the smooth approximations in the preceding proof. Integrating along
the shorter arc and passing to the limit gives
\[
\left|F\left(\kappa\left(x,t\right)\right)-F\left(\kappa\left(y,t\right)\right)\right|\le C\ell\left(x,y,t\right).
\]
Since the inverse signed power is $1/\alpha$-H\"older, the curvature is $1/\alpha$-H\"older in arclength. The Frenet equation therefore gives $C^{2,1/\alpha}$ regularity of each slice in arclength. Interior parabolic regularity gives smoothness near a point of nonzero curvature.

For sharpness, suppose $\alpha>1$ and the initial curve is nonconvex.
Let $\theta$ be a lifted tangent angle in a fixed periodic material
coordinate $u\in\mathbb R/\mathbb Z$, and put $g=|\partial_uX|$ and $m=1+1/\alpha$.
The speed gradient estimate and $\partial_t\log g=-|F\left(\kappa\right)|^m$
give local Lipschitz continuity of $\theta$ and $g$. By approximation,
$g\theta_t=\partial_uF\left(g^{-1}\theta_u\right)$ holds weakly.

Since
\[
D\left(t\right)=\max_{a\le b\le a+1}
\left(\theta\left(a,t\right)-\theta\left(b,t\right)\right)
\]
is locally Lipschitz, initially positive and eventually zero,
$D^\prime<0$ on a set of positive measure. Fix such a time $t$.
Both endpoints of a maximizing arc $\left[a,b\right]$ have zero curvature.

If $\kappa\left(\cdot,t\right)\in C^\beta$ for some $\beta>1/\alpha$,
then $\theta\left(u,t\right)-\theta\left(a,t\right)=o\left(|u-a|^m\right)$.
Thus, for small $\varepsilon>0$,
\[
\psi=\theta\left(a,t\right)-\varepsilon\left(|u-a|^m+\tau-t\right)
\]
is a local lower barrier, since
\[
\partial_uF(g^{-1}\psi_u)
=-(m\varepsilon)^\alpha\partial_u(g^{-\alpha}(u-a))
\ge-C\varepsilon^\alpha\ge g\psi_\tau.
\]
The initial expansion and continuity give $\psi\le\theta$
on the parabolic boundary of a sufficiently small cylinder.
Testing with $(\psi-\theta)_+$ and using the monotonicity of $F$
and $g_\tau\le0$ yields $\psi\le\theta$ throughout the cylinder.
Together with the analogous upper barrier at $b$, this gives
$D^\prime\left(t\right)\ge-2\varepsilon$, a contradiction.

It remains to identify the time normalization. By the length variation and the uniform convergence $\kappa L\to2\pi$, we have
\[
-\frac{\mathrm d}{\mathrm dt}\left(\frac{L}{2\pi}\right)^{1+\alpha}=\frac{1+\alpha}{L}\int_{\Sigma_t}\left|\frac{\kappa L}{2\pi}\right|^{1+\alpha}\,\mathrm ds\to1+\alpha.
\]
Since $L\to0$ as $t\to T$, integration from $t$ to $T$ gives
\[
\lim_{t\to T}\frac{L\left(t\right)}{2\pi\left(\left(1+\alpha\right)\left(T-t\right)\right)^{1/\left(1+\alpha\right)}}=1.
\]
Thus the stated rescaling differs from the rescaling to length $2\pi$ by a scalar factor tending to one and converges smoothly to the same unit circle.
\end{proof}
\section{Sublinear Power Curvature Flows}\label{section2}
This section concerns $\alpha$-power curvature flows for $0<\alpha<1$. Existence and regularity have been established in \cite{Angenent-Sapiro-Tannenbaum} and \cite{Chou-Zhu}. Once the curve becomes convex,
it is smooth and strictly convex at all subsequent times by
\cite[Theorem~II2.8]{Andrews-1998}. Point extinction and the limiting shapes for $\alpha\ge1/3$ then follow from
\cite{Andrews-1996,Andrews-1998,Andrews-2003}.
Thus, to complete the proof of Theorem~\ref{thm:main}, it suffices to establish
the following convexification result.
\begin{theorem}\label{thm:sublinear}
Every smooth embedded closed plane curve evolving by the signed $\alpha$-power curvature flow with $0<\alpha<1$ becomes convex before extinction.
\end{theorem}
\subsection{Concave Arcs and Fixed Graphs}
For a plane curve with curvature $\kappa$, a maximal convex arc is a connected component of $\left\{\kappa\ge0\right\}$ containing a point of positive curvature, while a concave arc is the closure of a connected component of the complement of the union of the maximal convex arcs. For a solution $\left\{\Sigma_t\right\}$ parametrized by $X\colon\Sigma\times\left[0,T\right)\to\mathbb R^2$ to the $\alpha$-power curvature flow for $0<\alpha<1$, we can control the number of concave arcs and their images under the tangent map.
\begin{lemma}\label{lem:concave-arcs}
There exists $t_0\in\left(0,T\right)$ such that for any $t\in\left[t_0,T\right)$, the number of concave arcs is finite and constant, and the tangent-map image $\mathrm T_t\left\{\kappa<0\right\}$ is contained in a fixed compact subset of $\mathbb S^1$ of angular measure less than $\pi/2$.
\end{lemma}
\begin{proof}
By \cite[Proposition~8.8, Lemma~8.11, and p.~218]{Chou-Zhu}, the number of concave arcs is finite and constant for all sufficiently late times, and the tangent image of each evolving concave arc is nested in time. By Theorem~8.1 of \cite{Chou-Zhu},
\[
\limsup_{t\to T}\mathcal H^1\left(\mathrm T_t\left\{\kappa\le0\right\}\right)\le\limsup_{t\to T}\int_{\Sigma_t}\kappa_-\mathrm ds=0.
\]
Choose $t_0<T$ sufficiently late that the compact set $\mathrm K=\mathrm T_{t_0}\left\{\kappa\le0\right\}$ has angular measure less than $\pi/2$. By nesting, $\mathrm T_t\left\{\kappa<0\right\}\subseteq\mathrm K$ for every $t\in\left[t_0,T\right)$.
\end{proof}

For any fixed orthonormal coordinate system $\left(x,y\right)$ and any $t\in\left[0,T\right)$, the projected interval $\left[a\left(t\right),b\left(t\right)\right]$ of $\Sigma_t$ is given by
\[
a\left(t\right)=\inf_{\Sigma_t}x,\ b\left(t\right)=\sup_{\Sigma_t}x.
\]
For $x\in\left[a\left(t\right),b\left(t\right)\right]$, the maximal and minimal heights of $\Sigma_t$ at $x$ are defined by
\[
f\left(x,t\right)=\sup\left\{y:\left(x,y\right)\in\Sigma_t\right\},\ g\left(x,t\right)=\inf\left\{y:\left(x,y\right)\in\Sigma_t\right\}.
\]
We also define the projected width $w\left(t\right)=b\left(t\right)-a\left(t\right)$, the amplitude $h\left(x,t\right)=f\left(x,t\right)-g\left(x,t\right)$, and the maximal amplitude
\[
H\left(t\right)=\sup_{a\left(t\right)<x<b\left(t\right)}h\left(x,t\right).
\]
\begin{lemma}
There exists an orthonormal coordinate system $\left(x,y\right)$ such that for any $t\in\left[t_0,T\right)$, the domain enclosed by $\Sigma_t$ is given by
\[
\Omega_t=\left\{\left(x,y\right)\in\mathbb R^2:a\left(t\right)<x<b\left(t\right),g\left(x,t\right)<y<f\left(x,t\right)\right\},
\]
where $a$ is nondecreasing and $b$ is nonincreasing, and $f\left(x,t\right),g\left(x,t\right)$ are $C^2$ on $\left(a\left(t\right),b\left(t\right)\right)$ and extend continuously to $\left[a\left(t\right),b\left(t\right)\right]$. In case the limit is a line segment, the coordinate system can be chosen to make it nonvertical. The maximal amplitude $H\left(t\right)$ converges to $0$ as $t\to T$.

For $u=f$ or $u=-g$, the closure of
\[
Q_t^u=\left\{x\in\left(a\left(t\right),b\left(t\right)\right):u_{xx}\left(x,t\right)>0\right\}
\]
is contained in the open interval $\left(a\left(t\right),b\left(t\right)\right)$, and there exists a constant $P>0$ depending on $t_0$ and the coordinate system such that
\[
\sup_{Q^u}\left|u_x\right|\le P,
\]
where $Q^u$ is the union of $Q^u_t\times\left\{t\right\}$ for all $t\in\left[t_0,T\right)$.
\end{lemma}
\begin{proof}
By Lemma~\ref{lem:concave-arcs}, there exist $e\in\mathbb S^1$ and $\delta>0$ such that for $t_0\le t<T$,
\[
\left(\left[e-\delta,e+\delta\right]\cup\left[-e-\delta,-e+\delta\right]\right)\cap\mathrm T_t\left\{\kappa<0\right\}=\emptyset.
\]
If the terminal set is a nontrivial line segment, choose $e$ additionally not parallel to that segment. Complete $e$ to a fixed orthonormal coordinate system, in which $e$ is the upward vertical direction.

For any $t\in\left[t_0,T\right)$, consider one connected component $I$ of the preimage of $\left(e-\delta,e+\delta\right)$ under the map $\mathrm T_t$. Then the restriction $\mathrm T_t\colon I\to\left(e-\delta,e+\delta\right)$ is a nondecreasing surjective map. For any regular value $v\in\left(e-\delta,e+\delta\right)$ of $\mathrm T_t$, $I\cap\mathrm T_t^{-1}\left(v\right)$ consists of a single point and contributes $+1$ to the degree of the tangent map. Since the total degree is one, there is exactly one such component, and $\mathrm T_t^{-1}\left(e-\delta,e+\delta\right)$ is an open interval. Therefore, by monotonicity, $\mathrm T_t^{-1}\left(e\right)$ is a (possibly degenerate) segment lying in $\left\{x=b\left(t\right)\right\}$. Similarly, $\mathrm T_t^{-1}\left(-e\right)$ is a segment lying in $\left\{x=a\left(t\right)\right\}$.

Removing $\mathrm T_t^{-1}\left(e\right)$ and $\mathrm T_t^{-1}\left(-e\right)$ leaves two open arcs. The tangent is never vertical on either remaining arc, so each is a graph over $\left(a\left(t\right),b\left(t\right)\right)$ whose defining function extends continuously to $\left[a\left(t\right),b\left(t\right)\right]$. By the Jordan curve theorem, the domain enclosed by $\Sigma_t$ is given by
\[
\Omega_t=\left\{\left(x,y\right)\in\mathbb R^2:a\left(t\right)<x<b\left(t\right),g\left(x,t\right)<y<f\left(x,t\right)\right\}.
\]
The functions $f$ and $g$ possess the same local $C^{2,\gamma}$-regularity as the curve on the open interval, and the monotonicity of $a$ and $b$ follows from the comparison principle.

Whether the limit is a point or a line segment, it is contained in a nonvertical line $y=\lambda_1x+\lambda_2$ by our coordinate choice. As $t\to T$,
\begin{align*}
H\left(t\right)\le&\sup_{a\left(t\right)<x<b\left(t\right)}\left(\left|f\left(x,t\right)-\lambda_1x-\lambda_2\right|+\left|g\left(x,t\right)-\lambda_1x-\lambda_2\right|\right)\\
\le&2\sup_{\Sigma_t}\left|y-\lambda_1x-\lambda_2\right|\to0.
\end{align*}

The curvature is nonnegative on the two open intervals
\[
\mathrm T_t^{-1}\left(e-\delta,e+\delta\right),\ \mathrm T_t^{-1}\left(-e-\delta,-e+\delta\right).
\]
Removing them leaves two compact intervals, each of which is contained in the interior of the graph of $f$ or $g$. For $u=f$ or $u=-g$,
\[
\mathrm T=\frac{\left(\mp1,-u_x\right)}{\sqrt{1+u_x^2}},\ \kappa=-\frac{u_{xx}}{\left(1+u_x^2\right)^{3/2}}.
\]
Then the closure of $Q_t^u$ is contained in the open interval $\left(a\left(t\right),b\left(t\right)\right)$, and $\left|u_x\right|$ has a uniform bound $P=\cot\delta$ on $Q^u$.
\end{proof}
\subsection{Almost Convexity and Time to Convexity}
Since $\Sigma_t$ evolves by signed $\alpha$-power curvature flow, both $f$ and $-g$ satisfy
\[
u_t=-\sqrt{1+u_x^2}F\left(\kappa\right)=B\left(u_x\right)F\left(u_{xx}\right),
\]
with
\[
B\left(p\right)=\left(1+p^2\right)^{\left(1-3\alpha\right)/2},\ F\left(\kappa\right)=\left(\operatorname{sgn}\kappa\right)\left|\kappa\right|^\alpha.
\]
For $u=f$ or $u=-g$, the three functions $u_t\left(x,t\right)$, $u_{xx}\left(x,t\right)$, and $-\kappa$ (at the corresponding point of $\Sigma_t$) share the same sign, and therefore $Q^u$ is their common positive domain. Since $\left|u_x\right|$ has a uniform bound $P$ on $Q^u$, $u_t$, $F\left(u_{xx}\right)$ and $F\left(-\kappa\right)$ are uniformly equivalent on $Q^u$.
\begin{lemma}\label{lem:almost-convexity}
There exists a constant $C_0>0$ depending on $t_0$ such that for each $t\in\left[t_0,T\right)$, we have
\[
\max\left\{f_t,-g_t\right\}\le C_0h,\ \max\left\{f_{xx},-g_{xx}\right\}\le C_0h^{1/\alpha},
\]
and $\kappa\ge-C_0H^{1/\alpha}$.
\end{lemma}
\begin{proof}
Let $M_0>0$ be an upper bound for $f_t$ and $-g_t$ over $\left(a\left(t_0\right),b\left(t_0\right)\right)$ at the time $t_0$. Differentiating the graph equation with respect to time on $Q^u$ gives
\[
u_{tt}=B\left(u_x\right)F^\prime\left(u_{xx}\right)u_{txx}+\frac{B^\prime\left(u_x\right)}{B\left(u_x\right)}u_tu_{tx}.
\]
Since the closure of $Q^u_t$ is contained in the corresponding open projected interval, we can apply the maximum principle to deduce $\max\left\{f_t,-g_t\right\}\le M_0$, and by the graph equation,
\[
\max\left\{f_{xx},-g_{xx}\right\}\le M_1:=\max_{\left|p\right|\le P}F^{-1}\left(\frac{M_0}{B\left(p\right)}\right).
\]

Now we prove
\[
h\ge c\left(t\right)\max\left\{\phi\left(\left(f_t\right)_+\right),\phi\left(\left(-g_t\right)_+\right)\right\}
\]
for some positive function $c$ and some nonnegative increasing function $\phi\in C^2\left[0,+\infty\right)$ vanishing at $0$, to be determined later. Choosing $c$ and $\phi$ such that
\begin{align}\label{c-phi-1}
0<\sup_{\left[t_0,T\right)}c\sup_{\left[0,M_0\right]}\phi<\inf_{x\in Q^f_{t_0}\cup Q^{-g}_{t_0}}h\left(x,t_0\right)
\end{align}
ensures our inequality holds strictly at $t_0$ on the union of $Q^f_{t_0}$ and $Q^{-g}_{t_0}$. Suppose the strict inequality is violated for the first time at $\left(x,t\right)$. After replacing $\left(f,g\right)$ by $\left(-g,-f\right)$ if necessary, we may assume that $-g_t\le f_t$ at $\left(x,t\right)$. Then the function $Z=h-c\phi\left(f_t\right)$ attains the local minimum $0$ at $\left(x,t\right)$ and $f_t\left(x,t\right)>0$. Eliminating $f_{tx}$ via $\partial_xZ=0$ and using the graph equation, we arrive at
\[
0\ge\frac1{f_t}\left(\frac\partial{\partial t}-B\left(f_x\right)F^\prime\left(f_{xx}\right)\frac{\partial^2}{\partial x^2}\right)Z=R+\frac\alpha{f_{xx}}\frac{\phi^{\prime\prime}}{c\left(\phi^\prime\right)^2}d^2-\frac{c^\prime\phi}{f_t},
\]
where
\[
d=f_x-g_x,\ R=1-\alpha+\alpha z-A_1\left|z\right|^\alpha\operatorname{sgn}z-A_2d,
\]
with
\[
A_1=\frac{B\left(g_x\right)}{B\left(f_x\right)},\ A_2=\frac{B^\prime\left(f_x\right)}{B\left(f_x\right)},\ z=\frac{g_{xx}}{f_{xx}}.
\]

We need a lower bound for $R$ to get a contradiction. Combining the assumption $-g_t\le f_t$ with the graph equation, we see that $z\ge-A_1^{-1/\alpha}$. Regarding $R$ as a function of $z\neq0$, we have $\partial_zR=\alpha-\alpha A_1\left|z\right|^{\alpha-1}$. An analysis of the monotonicity shows that the minimum can be attained only at $-A_1^{-1/\alpha}$ or at $A_1^{1/\left(1-\alpha\right)}$. Therefore,
\[
R\ge\min\left\{\left(1-\alpha\right)\left(1-A_1^{1/\left(1-\alpha\right)}\right)-A_2d,2-\alpha-\alpha A_1^{-1/\alpha}-A_2d\right\}.
\]
Now regard the two branches as smooth functions of $\left(f_x,g_x\right)$ over $\left[-P,P\right]\times\mathbb R$. On the diagonal, the first function and its gradient vanish, while the second one is a positive constant $2-2\alpha$. Then $R\ge-C_{\alpha,P}d^2$ on $\left[-P,P\right]\times\left[-2P,2P\right]$. On the remaining domain, we have $2\left|d\right|\ge\left|g_x\right|\ge2P$, and the explicit formulas for $B$ and $B^\prime$ give
\[
A_1^{1/\left(1-\alpha\right)}+A_1^{-1/\alpha}+\left|A_2d\right|\le C_{\alpha,P}\left(1+d^2\right).
\]
Together these estimates give $R\ge-C_{\alpha,P}d^2$.

If $c$ and $\phi$ satisfy
\begin{align}\label{c-phi-2}
c^\prime<0,\ \phi^\prime>0,\ \phi^{\prime\prime}>0,\ \sup_{\left[t_0,T\right)}c<\frac{\alpha}{M_1C_{\alpha,P}}\inf_{\left[0,M_0\right]}\frac{\phi^{\prime\prime}}{\left(\phi^\prime\right)^2},
\end{align}
we obtain a contradiction
\[
0\ge-C_{\alpha,P}d^2+\frac\alpha{M_1}\frac{\phi^{\prime\prime}}{c\left(\phi^\prime\right)^2}d^2-\frac{c^\prime\phi}{f_t}>0.
\]

Choosing $\phi\left(x\right)=x+x^2$ and $c\left(t\right)=\varepsilon\mathrm e^{-t}$ for sufficiently small $\varepsilon>0$ to satisfy conditions \eqref{c-phi-1} and \eqref{c-phi-2}, we obtain $\max\left\{f_t,-g_t\right\}\le Ch$. The estimates for $f_{xx},-g_{xx}$ and $\kappa$ follow from
\[
u_{xx}=F^{-1}\left(\frac{u_t}{B\left(u_x\right)}\right),\ \kappa=-\frac{u_{xx}}{\left(1+u_x^2\right)^{3/2}},
\]
and the upper bound $P$ for $\left|u_x\right|$ on $Q^u$.
\end{proof}
We now show that, starting from any sufficiently late time $t$, negative curvature can persist for at most a time interval proportional to $\Delta_t=w\left(t\right)^2H\left(t\right)^{1/\alpha-1}$.
\begin{lemma}\label{lem:concavity-removal}
There exist $t_1\in\left[t_0,T\right)$ and a constant $C_1>0$ depending on $t_0$ such that for any $t_*\in\left[t_1,T\right)$, if $t_*+C_1\Delta_{t_*}<T$, then $\kappa\ge0$ throughout the time interval $\left[t_*+C_1\Delta_{t_*},T\right)$.
\end{lemma}
\begin{proof}
Recall that convexity is equivalent to $u_t\le 0$ for $u=f$ and $u=-g$. Therefore, it suffices to show $u_t\le v$ on some time interval $\left[t_*,T_*\right]$ for some nonnegative function $v$, which vanishes at $T_*$ with $T_*-t_*$ proportional to $\Delta_{t_*}$. We choose $v$ to be of the following form:
\[
v\left(x,t\right)=V\left(t\right)\cos\left(k\left(x-\bar x\right)\right)
\]
on $\left(a\left(t_*\right),b\left(t_*\right)\right)\times\left[t_*,T_*\right]$ for some constants $k,\bar x$ and some function $V$ to be determined later. Note that $u_t$ satisfies
\[
u_{tt}=\alpha B\left(u_x\right)^{1/\alpha}u_t^{1-1/\alpha}u_{txx}+\frac{B^\prime\left(u_x\right)}{B\left(u_x\right)}u_tu_{tx}
\]
on $Q^u$. We calculate $v_{xx}=-k^2v\le0$ and
\begin{align*}
&v_t-\lambda v^{1-1/\alpha}v_{xx}-\mu v\left|v_x\right|\\
=&v\left(\frac{V^\prime}V+\lambda k^2v^{1-1/\alpha}-\mu kV\left|\sin\left(k\left(x-\bar x\right)\right)\right|\right)\\
\ge&v\left(\frac{V^\prime}V+\lambda k^2V^{1-1/\alpha}-\mu kV\right)\\
=&\lambda k^2V^{1-1/\alpha}v\left(\frac{V^\prime}{\lambda k^2V^{2-1/\alpha}}+1-\frac{\mu V^{1/\alpha}}{\lambda k}\right)
\end{align*}
for some constants $\lambda>0$ and $\mu\ge0$.

To apply the comparison principle, we choose
\[
\lambda=\alpha\min_{-P\le p\le P}B\left(p\right)^{1/\alpha},\ \mu=\max_{-P\le p\le P}\frac{\left|B^\prime\left(p\right)\right|}{B\left(p\right)}.
\]
To make $u_t<v$ at the initial time $t_*$, we set
\[
k=\frac\pi{2w\left(t_*\right)},\ \bar x=\frac{a\left(t_*\right)+b\left(t_*\right)}2,
\]
and
\[
V\left(t_*\right)=2\sqrt2C_0H\left(t_*\right)\ge2\sqrt2\sup_{a\left(t_*\right)<x<b\left(t_*\right)}u_t\left(x,t_*\right)_+
\]
with $C_0$ given in Lemma~\ref{lem:almost-convexity}. We will select an appropriate $V$ such that $v$ is a supersolution to the PDE involving $\lambda$ and $\mu$. Let $V$ be the solution to the ODE
\[
\frac{V^\prime}{\lambda k^2V^{2-1/\alpha}}=-\frac12
\]
with the initial value $V\left(t_*\right)$. Then
\[
V\left(t\right)=\left(V\left(t_*\right)^{1/\alpha-1}-\frac{1-\alpha}{2\alpha}\lambda k^2\left(t-t_*\right)\right)^{\alpha/\left(1-\alpha\right)},
\]
for
\[
t_*\le t\le T_*:=t_*+\frac{2\alpha}{\left(1-\alpha\right)\lambda k^2}V\left(t_*\right)^{1/\alpha-1}.
\]
Since $V$ is nonincreasing and $H$ converges to $0$, there exists $t_1\in\left[t_0,T\right)$ such that for every $t_*\in\left[t_1,T\right)$,
\[
\frac{\mu V^{1/\alpha}}{\lambda k}\le\frac{\mu V\left(t_*\right)^{1/\alpha}}{\lambda k}\le Cw\left(t_0\right)H\left(t_*\right)^{1/\alpha}\le\frac14.
\]
Then for $t_*\le t<T_*$, $v$ is a supersolution:
\[
v_t-\lambda v^{1-1/\alpha}v_{xx}-\mu v\left|v_x\right|\ge\frac14\lambda k^2V^{1-1/\alpha}v>0.
\]
The estimate $u_t\le v$ follows by comparison of $u_t$ and $v$ on $Q^u_t$ for $t_*\le t<\min\left\{T_*,T\right\}$.

There exists $C_1>0$ depending only on $t_0$ such that
\[
T_*=t_*+\frac{2\alpha}{\left(1-\alpha\right)\lambda k^2}V\left(t_*\right)^{1/\alpha-1}\le t_*+C_1\Delta_{t_*}.
\]
If $t_*+C_1\Delta_{t_*}<T$, then $T_*<T$. Since $v$ converges to $0$ uniformly as $t\to T_*$, we see that $u_t\le0$ at $T_*$ and so convexity persists throughout the time interval $\left[t_*+C_1\Delta_{t_*},T\right)$.
\end{proof}
\subsection{Convexification}
By Lemma~\ref{lem:almost-convexity}, the solution is asymptotically convex in the sense that
\[
\max\left\{f_{xx},-g_{xx}\right\}\le C_0h^{1/\alpha}\le C_0H^{1/\alpha}\to0.
\]
We perturb $h=f-g$ by adding the nonnegative quadratic function
\[
\varphi\left(x,t\right)=2C_0H\left(t\right)^{1/\alpha}\left(a\left(t\right)-x\right)\left(x-b\left(t\right)\right)
\]
to make $\tilde h=h+\varphi$ concave with
\[
\tilde h_{xx}\le h_{xx}-2\left(f_{xx}\right)_+-2\left(-g_{xx}\right)_+=-\left|f_{xx}\right|-\left|g_{xx}\right|.
\]
For all sufficiently late times, we have the height bound
\[
\frac{H\left(t\right)}{w\left(t\right)}\min\left\{x-a\left(t\right),b\left(t\right)-x\right\}\le\tilde h\left(x,t\right)\le2h\left(x,t\right).
\]
The first inequality follows since the region below the graph and above the $x$-axis over $\left[a\left(t\right),b\left(t\right)\right]$ contains the triangle with base $\left[a\left(t\right),b\left(t\right)\right]$ on the $x$-axis and apex at a point where $\tilde h$ attains its maximum. The second inequality follows since
\[
\varphi\le2C_0wH^{1/\alpha}\min\left\{x-a,b-x\right\}\le2C_0w^2H^{1/\alpha-1}\tilde h
\]
and $H^{1/\alpha-1}\to0$ as $t\to T$. Integrating the height bound over $\left[a\left(t\right),b\left(t\right)\right]$ gives
\[
\frac18w\left(t\right)H\left(t\right)\le\operatorname{Area}\Omega_t\le w\left(t\right)H\left(t\right)\to0.
\]

For any fixed vertical strip $S=J\times\mathbb R$ for some interval $J\subseteq\mathbb R$,
\[
\left|\frac{\mathrm d}{\mathrm dt}\operatorname{Area}\left(\Omega_t\cap S\right)\right|\le\int_{\Sigma_t\cap S}\left|\kappa\right|^\alpha\mathrm ds\le L\left(t\right)^{1-\alpha}\left(\int_{\Sigma_t\cap S}\left|\kappa\right|\mathrm ds\right)^\alpha.
\]
Choosing $J=\mathbb R$, we have $w\left(t\right)H\left(t\right)\le8\operatorname{Area}\Omega_t\le C\left(T-t\right)$ since length is nonincreasing and total absolute curvature is bounded \cite[Theorem~8.1]{Chou-Zhu}.
\begin{proof}[Proof of Theorem~\ref{thm:sublinear}]
Suppose the curve never becomes convex. By Lemma~\ref{lem:concavity-removal}, $T-t\le C_1\Delta_t$ for all sufficiently late $t$. Hence $1/w\le CH^{1/\alpha-2}$ and $H^\alpha/w\le CH^{\left(1-\alpha\right)^2/\alpha}\to0$. Take $\tau_0$ sufficiently late and let $\tau_1$ be a time when $H^\alpha/w$ attains the maximum over $\left[\tau_0,T\right)$. Since $w$ is nonincreasing, $H\le H\left(\tau_1\right)$ on $\left[\tau_1,T\right)$.

Since $\alpha<1$, we can fix $\delta>0$ so small that $\delta^\alpha\ge16\delta$. Since $H\to0$, choose $\tau_2>\tau_1$ with $H\left(\tau_2\right)=\delta H\left(\tau_1\right)$. Maximality gives $w\left(\tau_2\right)\ge\delta^\alpha w\left(\tau_1\right)$. Consider the strip $S$ over the middle half $J$ of $\left[a\left(\tau_2\right),b\left(\tau_2\right)\right]$. By nesting, throughout $\left[\tau_1,\tau_2\right]$ its base stays at distance at least $\delta^\alpha w\left(\tau_1\right)/4$ from both endpoints of the projection. Hence on this base
\[
h\left(x,\tau_1\right)\ge\frac{\delta^\alpha}{8}H\left(\tau_1\right)\ge2\delta H\left(\tau_1\right),\ h\left(x,\tau_2\right)\le\delta H\left(\tau_1\right).
\]
Thus the area lost in the strip is at least $\delta^{1+\alpha}w\left(\tau_1\right)H\left(\tau_1\right)/2$.

For $\tau_1\le\tau\le\tau_2$, the concave function $\tilde h\left(\cdot,\tau\right)$ lies between $0$ and $2H\left(\tau_1\right)$. Comparing with the chords to the endpoints gives $\left|\tilde h_x\right|\le CH\left(\tau_1\right)/w\left(\tau_1\right)$ in the strip. Integrating over the two arcs in the strip and over their common projection gives
\[
\int_{\Sigma_\tau\cap S}\left|\kappa\right|\mathrm ds=\int_J\left(\frac{\left|f_{xx}\right|}{1+f_x^2}+\frac{\left|g_{xx}\right|}{1+g_x^2}\right)\mathrm dx\le-\int_J\tilde h_{xx}\mathrm dx\le C\frac{H\left(\tau_1\right)}{w\left(\tau_1\right)}.
\]
Applying the area estimate in the strip and using $T-\tau_1\le C_1\Delta_{\tau_1}$, we obtain
\[
1\le C\frac{T-\tau_1}{w\left(\tau_1\right)H\left(\tau_1\right)}\left(\frac{H\left(\tau_1\right)}{w\left(\tau_1\right)}\right)^\alpha\le C\left(w\left(\tau_1\right)H\left(\tau_1\right)^{1/\alpha-1}\right)^{1-\alpha}\to0,
\]
a contradiction since $w$ is bounded, $H\to0$ and we can take $\tau_0$ arbitrarily late.
\end{proof}
\section*{Acknowledgements}
This work was supported by Discovery Projects grant DP250103952 of the Australian Research Council.
The second author would like to thank Professor Yu Yuan for drawing her attention to the critical case of this problem during a talk at the University of Washington.

\end{document}